\documentclass[aap,preprint]{imsart}

\RequirePackage{amsthm,amsmath,amsfonts,amssymb}
\RequirePackage[numbers,sort]{natbib}
\RequirePackage[hidelinks]{hyperref}
\RequirePackage{xcolor}
\definecolor{AAPold}{RGB}{20,57,150}
\definecolor{AAPnew}{RGB}{161,20,30}
\DeclareRobustCommand{\EuclideanSpace}{\ensuremath{\mathbb R^d}}
\startlocaldefs
\theoremstyle{plain}
\newtheorem{theorem}{Theorem}[section]
\newtheorem{lemma}[theorem]{Lemma}
\newtheorem{proposition}[theorem]{Proposition}
\newtheorem{corollary}[theorem]{Corollary}
\theoremstyle{definition}
\newtheorem{definition}[theorem]{Definition}

\newtheorem{assumption}[theorem]{Assumption}

\newtheorem{example}[theorem]{Example}
\endlocaldefs

\begin{document}
\begin{frontmatter}
\title{A full large-deviation principle for entropy production of diffusion processes on \EuclideanSpace}
\runtitle{Large deviations for entropy production}
\begin{aug}
\author[A]{\fnms{Hao}~\snm{Ge}}
\address[A]{Beijing International Center for Mathematical Research,
Peking University, Beijing 100871, China}
\end{aug}
\begin{abstract}
We establish a full large-deviation principle for the sample-path entropy production of diffusion processes on $\mathbb R^d$, both under the stationary law and from every fixed initial state. The good rate function satisfies the Gallavotti--Cohen symmetry. Beyond a multiplicative Lyapunov condition, we assume that the stationary exponential moment has finite long-time growth rate at some positive tilt, a condition ensured by pointwise domination of the possibly unbounded local entropy-production rate by the Lyapunov return function. Weighted Feynman--Kac spectral analysis establishes the existence and analyticity of the scaled cumulant generating function (SCGF) throughout the interior of the region where the moment-growth rate is finite. The G\"artner--Ellis theorem yields the large-deviation upper bound and lower bounds corresponding to interior tilts. To obtain the remaining affine-tail lower bounds associated with finite non-steep endpoints, we develop an exponential tilting argument on bounded domains that exhaust \(\mathbb R^d\), using the convergence of their principal Dirichlet eigenvalues to the SCGF at interior parameter values and their divergence beyond the finite endpoints.
\end{abstract}

\end{frontmatter}

\section{Introduction}

Entropy production quantifies the time-reversal asymmetry of stationary
dynamics \cite{EvansCohenMorriss1993,GallavottiCohen1995,Kurchan1998,
LebowitzSpohn1999,JiangQianQian2004}.  Let \(W_t\) denote the sample-path entropy production up to time
\(t\).  Its mean rate is nonnegative and vanishes when the process
is time-reversible.  For stationary diffusions, \(W_t\) is the
logarithmic Radon--Nikodym derivative of the forward path law with respect to
its time reversal \cite[Chs.~3--4]{JiangQianQian2004}; see also
\cite{DaCostaPavliotis2023}.

Numerical evidence for a symmetry between positive and negative fluctuations of sample-path entropy production appeared in \cite{EvansCohenMorriss1993}. Gallavotti and Cohen formulated this symmetry as a large-deviation relation for chaotic dynamics \cite{GallavottiCohen1995}, with extensions to stochastic dynamics in \cite{Kurchan1998,LebowitzSpohn1999}. For rigorous results on finite-state Markov chains, see also \cite{JiangQianZhang2003}. These relations between positive and negative fluctuations are known as fluctuation theorems.

A large-deviation principle (LDP) quantifies fluctuations of \(W_t/t\) away from its typical value on the exponential scale. Central limit theorems, moderate deviation principles, and laws of the iterated logarithm for sample-path entropy production have been established for Ornstein--Uhlenbeck processes and stochastic differential equations under dissipativity conditions \cite{WangXu2014,WangXiongXu2015}. These results, however, do not establish the global speed-\(t\) LDP considered here. More generally, whenever the forward and reversed stationary path-space measures are equivalent, time reversal directly yields a finite-time symmetry of the corresponding cumulant-generating function. Together with an LDP, this identity yields the fluctuation theorem. By itself, however, it guarantees neither the existence of a long-time scaled cumulant generating function (SCGF) nor the bounds required for a full LDP.

On $\mathbb R^d$, the coefficients entering the sample-path entropy
production may be unbounded. After localization, Girsanov's theorem
represents the tilted evolution as a Feynman--Kac semigroup with
a modified drift and a potential. Both may be unbounded, so their
growth must be controlled to establish the spectral properties
needed to identify the SCGF.

For linear and Gaussian models, the underlying structure often allows explicit analysis of entropy-production fluctuations. Chen et al. \cite{ChenGeXiong2015} established a steady-state fluctuation theorem for a diffusion in a magnetic field, obtaining explicit expressions for the SCGF and rate function through a Karhunen--Lo\`eve expansion of a complex Ornstein--Uhlenbeck process. Budhiraja et al. \cite{BudhirajaChenXu2020} studied the corresponding problem for multidimensional Ornstein--Uhlenbeck processes with normal stable drift matrices commuting with the diffusion covariance. In a different setting, Jak\v{s}i\'c et al. \cite{JaksicPilletShirikyan2016} studied entropy-production fluctuations in Gaussian dynamical systems, including their large-deviation properties and fluctuation relations. For thermally driven harmonic networks, \cite{JaksicPilletShirikyan2017} established a global LDP for a canonical entropy-production functional and investigated the influence of boundary terms on its large-deviation behavior. More generally, du Buisson and Touchette \cite{DuBuissonTouchette2023,DuBuissonTouchette2025Erratum} developed large-deviation methods for time-integrated observables of linear diffusions through Riccati-type equations.

For gradient diffusions with a bounded nonconservative perturbation,
Bertini and Di Ges\`u \cite{BertiniDiGesu2015} proved a full LDP
for the Gallavotti--Cohen work functional at fixed noise under the
stationary law. In the small-noise limit, they characterized the rate
function by a variational problem involving the Freidlin--Wentzell action. Raqu\'epas \cite{Raquepas2024} considered gradient diffusions with globally Lipschitz nonconservative perturbations and studied a family of entropy-production functionals differing by boundary terms. He established a local LDP with Gallavotti--Cohen symmetry and investigated the vanishing-noise limit. For bounded perturbations, his results also yield a global fixed-noise LDP, provided the integrability condition on boundary terms and initial laws holds for every tilt (Remark~3.6). For anharmonic heat-conduction chains coupled to reservoirs at different temperatures, Rey-Bellet and Thomas \cite{ReyBelletThomas2002} proved a Gallavotti--Cohen fluctuation theorem using model-specific analytic estimates.

The existing results do not fully cover diffusions with unbounded or non-globally Lipschitz current velocities. For instance, Example~\ref{ellapp:prop:nonsteep-example} has an unbounded rotational current velocity and exhibits finite non-steep endpoints of the SCGF. In this example no gradient decomposition can have a bounded perturbation, since the circulation of the drift around a circle grows quadratically in its radius, hence the bounded-perturbation assumptions of \cite[Theorem~2.1]{BertiniDiGesu2015} and \cite[Remark~3.6]{Raquepas2024} do not apply directly. Moreover, the non-steep endpoints give rise to affine tails of the rate function, whose large-deviation lower bounds cannot be obtained by fixed exponential tilts in the interior of the moment-growth domain.

Our aim is to establish a full LDP for the sample-path entropy production of uniformly nondegenerate diffusions with possibly unbounded coefficients. Theorem~\ref{ellapp:rem:abstract} shows that if a multiplicative Lyapunov condition holds and the stationary moment-growth domain
contains at least one positive tilt, then the SCGF exists and is
analytic throughout the interior of that domain. Moreover, a full LDP holds under both types of initial conditions, with the same good convex rate function satisfying the Gallavotti--Cohen symmetry.

Theorem~\ref{ellapp:prop:QH-inputs} and Corollary~\ref{ellapp:cor:boundedq} provide concrete sufficient conditions. The theorem requires the local entropy-production rate to be dominated by the return function of the same Lyapunov pair, ensuring both finite mean entropy production and the required moment-growth condition. Verifying this condition requires some knowledge of the stationary density or its logarithmic gradient, but not necessarily an explicit formula for the density. The domination criterion accommodates current velocities that are not globally Lipschitz and state-dependent diffusion matrices without a global upper bound. When the local entropy-production rate is bounded, the corollary further establishes that the SCGF is finite and real-analytic on the entire real line.

The proof has two main technical components. The first is a weighted Feynman--Kac spectral analysis that establishes the existence and analyticity of the SCGF throughout the interior of the moment-growth domain, yielding the large-deviation upper bound and lower bounds associated with interior tilts. The second addresses the remaining affine-tail lower bounds at finite non-steep endpoints, where fixed interior tilts do not suffice. This requires an exponential tilting argument on bounded domains exhausting $\mathbb R^d$, together with an analysis of the corresponding principal Dirichlet eigenvalues.

The weighted Feynman--Kac spectral approach is closely related to earlier work on semigroups acting on weighted supremum spaces \cite{KontoyiannisMeyn2003,KontoyiannisMeyn2005,FerreRoussetStoltz2021}. In particular, the stability theory of \cite{FerreRoussetStoltz2021} applies once the required Lyapunov, minorization/irreducibility, and local regularity conditions are verified. Ferr\'e and Stoltz \cite{FerreStoltz2020} established large-deviation principles for empirical measures in weighted topologies under a Witten--Lyapunov condition, requiring the observable weight to grow strictly more slowly than the Lyapunov return function. For additive functionals involving stochastic integrals, Baxendale \cite{Baxendale2025} obtained weighted spectral asymptotics and analyticity under hypoellipticity, positivity, and growth conditions, using a common weight at neighboring tilts. Our sufficient condition allows the local entropy-production rate to grow at the same order as the Lyapunov return function.

The spectral analysis exploits the entropy-production structure, in which the martingale and finite-variation terms are governed by the same local rate $q$. This allows the drift change and occupation potential arising from exponential tilting to be controlled simultaneously. Exponential Lyapunov weights control negative tilts, while interpolation with positive resolvent solutions provides suitable weights for nonnegative tilts. Weighted spectral stability then yields an analytic SCGF on $(-1,\theta_+)$, and fluctuation symmetry extends the stationary conclusion to the entire interior of the moment-growth domain. The G\"artner--Ellis theorem then gives the large-deviation upper bound and the lower bounds corresponding to interior tilts.

To establish the remaining affine-tail lower bounds, we use exponential tilting on bounded domains that exhaust $\mathbb R^d$, in the spirit of the exponential tilting of path measures in \cite[equation~(26)]{ChetriteTouchette2015Variational}. The principal Dirichlet eigenvalue determines the exponential normalization, while its derivative gives the mean entropy-production rate under the tilted measure. The key is to show that these eigenvalues converge to the SCGF for interior tilts and diverge beyond the finite endpoints of the moment-growth domain. Separately, local parabolic Harnack estimates, together with the Dirichlet approximation, identify the same SCGF for every fixed initial state.

The exterior divergence is proved by contradiction. If the Dirichlet eigenvalues remained bounded as the domains exhaust $\mathbb R^d$ at a tilt beyond a finite endpoint of the moment-growth domain, their limit would yield a positive global eigenfunction. Recurrence and interpolation then allow the construction of a single integrable weight dominating suitable positive and negative powers of this eigenfunction. Together with H\"older's inequality and the eigenfunction estimate, this integrability would imply a finite stationary exponential moment-growth rate at an intermediate tilt that still lies beyond the same endpoint, contradicting the definition of the moment-growth domain. Combined with convexity, this divergence allows domain-dependent tilts to recover the affine-tail lower bounds.

Section~\ref{ellapp:sec:model} introduces the setting, and Section~\ref{ellapp:sec:main} states the abstract main theorem and provides concrete sufficient conditions. Section~\ref{ellapp:sec:arch} develops the weighted Feynman--Kac spectral analysis and identifies the SCGF. Section~\ref{ellapp:sec:steep} establishes the bounded-domain exponential-tilting lower bounds and the spectral exhaustion results needed to handle affine tails. Section~\ref{ellapp:sec:main-proof} completes the proof of the full LDP, including the result for fixed initial states. Section~\ref{ellapp:sec:examples} presents examples and discusses the scope and limitations of the results. The appendices contain auxiliary arguments and proofs for the examples.

\section{Common setting and entropy production}\label{ellapp:sec:model}

Fix an integer \(d\ge1\) and a H\"older exponent
\(\alpha\in(0,1)\).  Let \(\mathsf B=(\mathsf B_t)_{t\ge0}\) be a standard
\(d\)-dimensional Brownian motion.  Let
\(A:\mathbb R^d\to\mathbb R^{d\times d}\) and
\(b:\mathbb R^d\to\mathbb R^d\) be, respectively, the diffusion matrix and
the drift coefficient in the divergence-form generator
\[
 L=\tfrac12\operatorname{div}(A\nabla)+b\cdot\nabla
 \ =\ \tfrac12\operatorname{tr}\!\big(A\nabla^2\big)+\Big(b+\tfrac12\operatorname{div}A\Big)\!\cdot\!\nabla,
\]
where $(\operatorname{div}A)_j=\sum_i\partial_iA_{ij}$.  Let
\(\sigma:=A^{1/2}\) be the principal symmetric square root, so that
\(A=\sigma\sigma^T\).  The corresponding It\^o equation is
\begin{equation}\label{ellapp:eq:sde}
 dX_t=\Big(b+\tfrac12\operatorname{div}A\Big)(X_t)\,dt+\sigma(X_t)\,d\mathsf B_t.
\end{equation}

\begin{assumption}[uniform nondegeneracy]\label{ellapp:a:E}
\(A=A^T\) satisfies \(\xi^TA(x)\xi\ge\lambda_0|\xi|^2\) for a fixed
\(\lambda_0>0\), every \(x\in\mathbb R^d\), and every
\(\xi\in\mathbb R^d\); and
\[
 A\in C^{2,\alpha}_{\mathrm{loc}},\qquad b\in C^{1,\alpha}_{\mathrm{loc}}.
\]
No global upper bound on \(A\) is assumed.
\end{assumption}
The additional derivative on $A$ makes the It\^o drift
$b+\tfrac12\operatorname{div}A$ locally Lipschitz.  The square-root map is
smooth on the positive-definite cone; hence
\(\sigma\in C_{\rm loc}^{2,\alpha}\), and is local Lipschitz
continuous. 

\begin{assumption}[multiplicative Lyapunov condition]\label{ellapp:a:L}
There are a constant \(\beta_*>0\), a proper function
\(\Psi\in C^2\), and a measurable, locally bounded function
\(H(x)\to\infty\) such that, outside a compact set,
\begin{equation}\label{ellapp:eq:direct-multiplicative}
 L\Psi+\frac{\beta_*}{2}\Gamma_\Psi\le-H,
 \qquad \Gamma_\Psi:=\nabla\Psi^TA\nabla\Psi .
\end{equation}
We call \(\Psi\) the \emph{Lyapunov function} and \(H\) the
\emph{return function} throughout the paper.
Here proper means that \(\Psi\) has compact sublevel sets.  Equivalently,
\[
 \frac{Le^{\beta_*\Psi}}{e^{\beta_*\Psi}}\le-\beta_*H,
\]
which is the continuous-time generator Lyapunov condition in
\cite[Assumption~4, with \(f=0\)]{FerreRoussetStoltz2021} and is the
continuous-time analogue of the multiplicative drift conditions in
\cite{KontoyiannisMeyn2005}.  A common stronger sufficient condition is
\[
 L\Psi\le-H,\qquad \Gamma_\Psi\le C_\Gamma H.
\]
Indeed, after choosing \(\beta_*>0\) sufficiently small and rescaling
\(H\) by a positive constant, the displayed pair implies
\eqref{ellapp:eq:direct-multiplicative}.  The converse is not asserted:
\eqref{ellapp:eq:direct-multiplicative} controls the combination of
\(L\Psi\) and \(\Gamma_\Psi\), and it need not give a separate upper bound
on \(\Gamma_\Psi\) by \(H\).  The separated pair is used only as a
verification criterion; all arguments below use the direct condition
\eqref{ellapp:eq:direct-multiplicative}.
\end{assumption}

\begin{lemma}[invariant density]\label{ellapp:a:M}
Under Assumptions~\ref{ellapp:a:E} and~\ref{ellapp:a:L},
\eqref{ellapp:eq:sde} has a pathwise unique nonexplosive strong solution
with transition semigroup \((P_t)_{t\ge0}\).  It has a unique invariant
probability \(\mu\), satisfying
\[
 \int P_tg\,d\mu=\int g\,d\mu
 \qquad(t\ge0)
\]
for every bounded Borel function \(g\).  Moreover, \(\mu=\rho\,dx\), where
\[
 \rho>0\ \text{ everywhere},\qquad \text{and} \qquad \rho\in C^{2,\alpha}_{\mathrm{loc}}.
\]
It solves the stationary Fokker--Planck equation
\begin{equation}\label{ellapp:eq:stationary-density}
 0=L^*\rho
 =\frac12 A_{ij}\partial_{ij}\rho
   +\left(\frac12\partial_iA_{ij}-b_j\right)\partial_j\rho
   -(\partial_jb_j)\rho ,
\end{equation}
with repeated indices summed from \(1\) to \(d\).
\end{lemma}
The proof is given in Appendix~\ref{ellapp:app:invariant-density-proof}.

\begin{lemma}[Lyapunov integrability]\label{ellapp:lem:integrability}
Under Assumptions~\ref{ellapp:a:E} and~\ref{ellapp:a:L}, the following
statements hold.
\begin{enumerate}\renewcommand{\labelenumi}{\textnormal{(\alph{enumi})}}
\item For any triple $(\beta_*,\Psi,H)$ satisfying
Assumption~\ref{ellapp:a:L}, one has
$\int e^{\beta\Psi}\,d\mu<\infty$ for every $\beta\le\beta_*$.
\item One has \(\int H\,d\mu<\infty\).
\end{enumerate}
\end{lemma}
The proof is given in Appendix~\ref{ellapp:app:integrability-proof}.

Following \cite[Ch.~4, \S4.2]{JiangQianQian2004}, define the
\emph{stationary probability current} \(J\) and the
\emph{current velocity} \(u\) by
\[
 J:=\rho b-\tfrac12A\nabla\rho,\qquad u:=J/\rho,\qquad\text{equivalently}\qquad
 b=\tfrac12A\nabla\log\rho+u.
\]
Consequently, $u\in C^{1,\alpha}_{\rm loc}$. In the Helmholtz decomposition of
\cite[Proposition~3.7]{DaCostaPavliotis2023}, \(u\) is precisely the
time-irreversible part of the drift.
Stationarity, $L^*\rho=0$, reads
\(\operatorname{div}J=\operatorname{div}(\rho u)=0\).

Define the vector field \(c\) and the nonnegative function \(q\) by
\[
 c\ :=\ 2A^{-1}u\in\mathbb R^d,\qquad q\ :=\ c^TAc\ =\ 4\,u^TA^{-1}u\ \ge\ 0.
\]
Write $\mathcal F_0^t=\sigma(X_s:0\le s\le t)$ and let
\[
 M_t\ :=\ X_t-X_0-\int_0^t\Big(b+\tfrac12\operatorname{div}A\Big)(X_s)\,ds
\]
be the continuous local-martingale part of $X$.  Define the sample-path
entropy production by
\begin{equation}\label{ellapp:eq:Wdef}
 W_t\ :=\ \int_0^t c(X_s)^T\,dM_s\ +\ \tfrac12\int_0^t q(X_s)\,ds.
\end{equation}
Equivalently, \(W_t\) is the Stratonovich line integral
\[
W_t=\int_0^t c(X_s)^T\circ dX_s.
\]
This is the standard expression for the sample-path entropy production of
a diffusion in \cite[Chs.~3--4]{JiangQianQian2004}.

With the path shift
\((\Theta_t\omega)(s)=\omega(t+s)\), we have
\begin{equation}\label{ellapp:eq:Wadd}
 W_{t+s}=W_t+W_s\circ\Theta_t
 \qquad P_x\text{-almost surely},\quad x\in\mathbb R^d,\quad s,t\ge0.
\end{equation}

\(N_t:=\int_0^t c(X_s)^T\,dM_s\) is the local martingale term, and
\[
 d\langle N\rangle_t=q(X_t)\,dt,
 \qquad W_t=N_t+\tfrac12\langle N\rangle_t.
\]

The function \(q/2=2u^TA^{-1}u\) is the local total
entropy-production rate.  Its stationary mean is the
\emph{entropy production rate}
\cite[Eq.~(15)]{BoffiVandenEijnden2024}; see also
\cite[Theorem~4.1]{DaCostaPavliotis2023}:
\[
 e_p:=\frac12\int q\,d\mu\in[0,\infty].
\]
Under \(P_\mu\), the martingale \(N\) is square-integrable whenever
\(e_p<\infty\), as in
\cite[p.~101, condition~(4.5)]{JiangQianQian2004} and
Lemma~\ref{ellapp:lem:ep} below.  Write \(P_\mu\) and \(P_x\) for the path
laws started from \(\mu\) and \(x\), respectively.

On \(C([0,t],\mathbb R^d)\), define the reversal map by
\[
 (r_t\omega)(s):=\omega(t-s),\qquad 0\le s\le t,
\]
and write \(P_\mu^-:=P_\mu\circ r_t^{-1}\) for the reversed law on
\(\mathcal F_0^t\).  For probability measures \(P\ll Q\), we use
\[
\operatorname{Ent}(P\mid Q):=\int\log\!\left(\frac{dP}{dQ}\right)dP
\]
for their relative entropy; by convention it is \(+\infty\) when
\(P\not\ll Q\).
Here and below, \(\mathbf1_C\) denotes the indicator of a set \(C\).

\begin{lemma}[finite-entropy time reversal]\label{ellapp:lem:ep}
Under Assumptions~\ref{ellapp:a:E} and~\ref{ellapp:a:L}, suppose
\(e_p<\infty\). Then on every finite time interval
\[
 \frac{dP_\mu^-}{dP_\mu}=e^{-W_t}\quad P_\mu\text{-a.s.},\qquad
 \mathbb E_\mu W_t=\operatorname{Ent}(P_\mu\mid P_\mu^-)=t e_p .
\]
Moreover $t^{-1}W_t\to e_p$ almost surely and in $L^1$.
\end{lemma}
The proof is given in Appendix~\ref{ellapp:app:ep-proof}.

Under the assumptions of Lemma~\ref{ellapp:lem:ep}, the
Radon--Nikodym chain rule for the involution \(r_t\) gives, for each fixed \(t>0\),
\begin{equation}\label{ellapp:eq:Wanti}
 W_t\circ r_t=-W_t\qquad P_\mu\text{-almost surely}.
\end{equation}

\section{Main results}\label{ellapp:sec:main}

\begin{definition}[SCGF and moment-growth domain]\label{ellapp:def:scgf}
For every $t>0$ and $\theta\in\mathbb R$ set
\begin{align*}
  \Lambda_t(\theta)&:=\tfrac1t\log\mathbb E_\mu e^{\theta W_t},\\
  \bar\Lambda(\theta)&:=\limsup_{t\to\infty}\Lambda_t(\theta),\\
  D&:=\{\theta\in\mathbb R:\bar\Lambda(\theta)<\infty\}.
\end{align*}
We call \(D\) the \emph{moment-growth domain}.

Set \(\theta_+=\sup D\ge0\), regarded as an extended real number. If the limit
\[
\Lambda(\theta):=\lim_{t\to\infty}\Lambda_t(\theta)
\]
exists and is finite for every \(\theta\in\operatorname{int}D\), we call \(\Lambda\) the scaled cumulant generating function (SCGF).
Each \(\Lambda_t\) is convex as an
extended-real-valued function by H\"older's inequality; hence, as their
finite pointwise limit, \(\Lambda\) is convex on \(\operatorname{int}D\).  When it
is differentiable there, convexity ensures that the following one-sided extended limits exist:
\[
 \Lambda_+=\lim_{\theta\uparrow\theta_+}\Lambda(\theta),\qquad
 x_+=\lim_{\theta\uparrow\theta_+}\Lambda'(\theta).
\]
Define the convex conjugate
of \(\bar\Lambda\) by
\[
 I(x):=\sup_{\theta\in\mathbb R}\{\theta x-\bar\Lambda(\theta)\}
 =\sup_{\theta\in D}\{\theta x-\bar\Lambda(\theta)\}.
\]
Because \(\bar\Lambda(0)=0\), the function \(I\) is nonnegative.  As the
Legendre--Fenchel transform of \(\bar\Lambda\), it is convex and lower
semicontinuous.
\end{definition}

\begin{lemma}[A single positive tilt]\label{ellapp:lem:one-positive-tilt}
	Under Assumptions~\ref{ellapp:a:E} and~\ref{ellapp:a:L}, let $X_0\sim\mu$.
	If $\mathbb E_\mu e^{\eta W_T}<\infty$ for some $\eta,T>0$, then
	\[ e_p\le\frac{1}{\eta T}\log\mathbb E_\mu e^{\eta W_T}<\infty . \]
	If $\bar\Lambda(\eta)<\infty$ for some $\eta>0$, then $e_p<\infty$ and $[-1,\eta]\subseteq D$; in particular, $0\in\operatorname{int}D$.
\end{lemma}
\begin{proof}
	Write $Q_t=\langle N\rangle_t$ and $Z_t=e^{-W_t}=\mathcal E(-N)_t$. As a positive local martingale, $Z$ is a supermartingale, whether or not $e_p$ is finite. Set $\tau_n=T\wedge\inf\{t:Q_t\ge n\}$. Conditional Jensen and optional sampling give
	\[ \mathbb E_\mu[Z_T^{-\eta}\mid\mathcal F_{\tau_n}]
	\ge(\mathbb E_\mu[Z_T\mid\mathcal F_{\tau_n}])^{-\eta}\ge Z_{\tau_n}^{-\eta}. \]
	Since $Q_{\tau_n}\le n$, the stopped martingale has mean zero. Taking expectations and applying Jensen again yields
	\[ \log\mathbb E_\mu e^{\eta W_T}\ge \eta\,\mathbb E_\mu W_{\tau_n}
	=\tfrac{\eta}{2}\mathbb E_\mu Q_{\tau_n}. \]
	Now $Q_{\tau_n}\uparrow Q_T$ and, by stationarity and Tonelli, $\mathbb E_\mu Q_T=T\int q\,d\mu=2T e_p$. This proves the first assertion.
	
	If $\bar\Lambda(\eta)<\infty$, the moment at $\eta$ is finite for all sufficiently large $T$, so the first assertion applies. Since $\mathbb E_\mu e^{-W_t}\le1$, H\"older's inequality gives, for $0<a<1$ and $\theta=-(1-a)+a\eta$,
	\[ \mathbb E_\mu e^{\theta W_t}\le(\mathbb E_\mu e^{-W_t})^{1-a}
	(\mathbb E_\mu e^{\eta W_t})^a\le(\mathbb E_\mu e^{\eta W_t})^a . \]
	Taking scaled logarithms and the limsup gives $\bar\Lambda(\theta)\le a\bar\Lambda(\eta)$. The two endpoints are already controlled, proving the claim.
\end{proof}


\begin{definition}[large-deviation principle]\label{ellapp:def:ldp}
Real-valued random variables \(Z_t\)
satisfy the large-deviation principle (LDP) with speed \(t\) and lower
semicontinuous rate function \(I:\mathbb R\to[0,+\infty]\) if
\begin{align*}
 \limsup_{t\to\infty}t^{-1}\log P\{Z_t\in F\}
 &\le-\inf_F I &&(F\subset\mathbb R\text{ closed}),\\
 \liminf_{t\to\infty}t^{-1}\log P\{Z_t\in G\}
 &\ge-\inf_G I &&(G\subset\mathbb R\text{ open}).
\end{align*}
The rate function is good if every finite sublevel set is compact.
\end{definition}
Here \(Z_t=W_t/t\).

\begin{lemma}[finite-time fluctuation identity and Gallavotti--Cohen symmetry]\label{ellapp:lem:fr}
Under Assumptions~\ref{ellapp:a:E} and~\ref{ellapp:a:L}, suppose that
$e_p<\infty$.  Then, for every finite $t>0$ and every $\theta\in\mathbb R$,
\[
 \mathbb E_\mu\bigl[e^{(-1-\theta)W_t}\bigr]\ =\ \mathbb E_\mu\bigl[e^{\theta W_t}\bigr].
\]
Moreover, $\bar\Lambda$ is convex, $\bar\Lambda(\theta)=\bar\Lambda(-1-\theta)$ for every $\theta\in\mathbb R$, and $D$ is
an interval invariant under the reflection \(\theta\mapsto-1-\theta\).  In
particular,
\[
 [-1,0]\subseteq D,\qquad
 \operatorname{int}D=(-1-\theta_+,\theta_+),
\]
and, if \(\theta_+<\infty\), the two endpoints either both belong to \(D\)
or both lie outside \(D\).  Wherever the SCGF limit exists, its reflected
partner exists with the same value.
\end{lemma}
\begin{proof}
The finite-time identity is proved in
\cite[Chs.~3--4]{JiangQianQian2004}.  Taking \(t^{-1}\log\) and the limsup gives the reflection of
\(\bar\Lambda\).  For \(T>0\), put
\[
 G_T(\theta):=\sup_{t\ge T}\Lambda_t(\theta).
\]
H\"older's inequality makes each \(\Lambda_t\), hence each tail supremum
\(G_T\), convex.  Since \(G_T\downarrow\bar\Lambda\) pointwise as
\(T\to\infty\), passing to the limit in the convexity inequality proves
that \(\bar\Lambda\) is convex.  Since
\(\Lambda_t(0)=\Lambda_t(-1)=0\), both \(-1\) and \(0\) belong to \(D\),
and convexity gives \([-1,0]\subseteq D\).  Thus \(D\) is an interval; the remaining
assertions follow from reflection.
\end{proof}

\begin{theorem}[full LDP under abstract moment-growth hypotheses]\label{ellapp:rem:abstract}
Under Assumptions~\ref{ellapp:a:E} and~\ref{ellapp:a:L}, suppose that $\bar\Lambda(\eta)<\infty$ for some $\eta>0$. Then $e_p<\infty$ and $0\in\operatorname{int}D$. With $\operatorname{int}D=(-1-\theta_+,\theta_+)$ as in Lemma~\ref{ellapp:lem:fr}, the following statements hold:
\begin{enumerate}\renewcommand{\labelenumi}{\textnormal{(\alph{enumi})}}
\item Under the stationary law \(P_\mu\), the SCGF \(\Lambda\) exists and
is finite, convex, and real-analytic on \(\operatorname{int}D\), with
\[
 \Lambda(\theta)=\Lambda(-1-\theta)\qquad(\theta\in\operatorname{int}D).
\]
\item For every \(z\in\mathbb R^d\) and every \(\theta\in \operatorname{int}D\),
\[
 \lim_{t\to\infty}\frac1t\log\mathbb E_z e^{\theta W_t}
 =\Lambda(\theta).
\]
\item Under \(P_\mu\) and under \(P_z\) for every
\(z\in\mathbb R^d\), \(W_t/t\) satisfies the speed-\(t\) LDP with the
same good convex rate function
\[
 I(x)=\sup_{\theta\in\mathbb R}\{\theta x-\bar\Lambda(\theta)\}
     =\sup_{\theta\in \operatorname{int}D}\{\theta x-\Lambda(\theta)\}.
\]
\item The rate function satisfies
\[
 I(x)=I(-x)-x\qquad(x\in\mathbb R).
\]
\end{enumerate}
\end{theorem}

Finite non-steep endpoints genuinely occur under these hypotheses (see Example~\ref{ellapp:prop:nonsteep-example}).
The complete lower bound in Theorem~\ref{ellapp:rem:abstract} therefore
addresses a phenomenon present within the stated class.

The conclusions under \(P_z\) for every \(z\) do not extend, under
the standing hypotheses alone, to arbitrary initial distributions:
Example~\ref{ellapp:prop:initial-law-failure} gives a geometrically
ergodic Ornstein--Uhlenbeck example for which the conclusions under each
\(P_z\) hold but an initial law without a suitable exponential-tail condition
destroys speed-\(t\)
exponential tightness.

The following condition on the stationary current ensures
$e_p<\infty$ and $0\in\operatorname{int}D$.

     \begin{assumption}[local entropy production rate dominated by the return function]\label{ellapp:a:QH}
For some pair $(\Psi,H)$ satisfying
Assumption~\ref{ellapp:a:L}, one additionally has
\[
 q\le C_qH
\]
outside a compact set, for some constant \(C_q<\infty\).
\end{assumption}

Theorem~\ref{ellapp:prop:QH-inputs} provides a practical verification procedure under Assumption~\ref{ellapp:a:E}: choose a Lyapunov pair \((\Psi,H)\) satisfying Assumption~\ref{ellapp:a:L}, compute \(u=b-\tfrac12A\nabla\log\rho\) and \(q=4u^TA^{-1}u\), and check \(q\le C_qH\) outside a compact set for the same pair. The theorem supplies both \(e_p<\infty\) and
\(0\in\operatorname{int}D\), so no separate SCGF calculation is needed.
This check uses information on the stationary density or its logarithmic
gradient, even when no closed formula for the density is available.
One useful sufficient bound is
\[
 q\le 8b^TA^{-1}b+
       2(\nabla\log\rho)^TA\nabla\log\rho.
\]
Thus suitable bounds on both terms provide one way to check the
domination condition.

Examples in Section~\ref{ellapp:sec:examples} show that these assumptions
cover Ornstein--Uhlenbeck diffusions with arbitrary Hurwitz-stable drift matrices and positive-definite diffusion matrices, as well as nonlinear diffusions with unbounded irreversible drift and
an unbounded local entropy-production rate.

Finite mean entropy production alone does not supply the moment-growth input.
Example~\ref{ellapp:prop:bare-failure} satisfies
Assumptions~\ref{ellapp:a:E} and~\ref{ellapp:a:L}, with \(e_p<\infty\),
but has \(\theta_+=0\) and fails speed-\(t\) exponential tightness.
Thus no speed-\(t\) LDP with a good rate function holds in that example.
It also fails Assumption~\ref{ellapp:a:QH}.

\begin{theorem}\label{ellapp:prop:QH-inputs}
Under Assumptions~\ref{ellapp:a:E},~\ref{ellapp:a:L},
and~\ref{ellapp:a:QH}, one has \(e_p<\infty\) and
\(0\in\operatorname{int}D\), and all conclusions of
Theorem~\ref{ellapp:rem:abstract} hold. In particular, the stationary and
every fixed-start SCGF agree on the whole interior of the moment-growth domain, and the
speed-\(t\) LDP holds under both types of initial condition with the same
good convex rate function satisfying the Gallavotti--Cohen symmetry.
\end{theorem}
\begin{corollary}\label{ellapp:cor:boundedq}
Under Assumptions~\ref{ellapp:a:E} and~\ref{ellapp:a:L}, suppose
\(\sup_{x\in\mathbb R^d}q(x)<\infty\).
Then \(e_p<\infty\), \(D=\operatorname{int}D=\mathbb R\), and under
\(P_\mu\) the SCGF \(\Lambda(\theta)\) exists
and is finite, convex, and real-analytic on \(\mathbb R\).  Under \(P_\mu\)
and under \(P_z\) for every \(z\in\mathbb R^d\),
\(W_t/t\) satisfies the LDP with the same good rate function \(I\), and
\[
 \Lambda(\theta)=\Lambda(-1-\theta),\qquad I(x)=I(-x)-x.
\]
\end{corollary}

For every \(z\in\mathbb R^d\), the fixed-start SCGF also equals
\(\Lambda(\theta)\) for every real tilt, by
Theorem~\ref{ellapp:rem:abstract}\textnormal{(b)}.

The proofs of Theorem~\ref{ellapp:prop:QH-inputs} and Corollary~\ref{ellapp:cor:boundedq}
are given in Section~\ref{ellapp:sec:verification-proofs}.

\section{Feynman--Kac semigroups and large deviations}\label{ellapp:sec:arch}

This section develops the tilted Feynman--Kac semigroup, the admissible
weights, and the spectral conclusions used in the proof of
Theorem~\ref{ellapp:rem:abstract}. The common setting is that of
Assumptions~\ref{ellapp:a:E} and~\ref{ellapp:a:L}; finite mean entropy production and the interior moment-growth condition are imposed where needed.

\subsection{Tilted semigroup and admissible weights}

For \(\theta\in\mathbb R\), write
$\kappa(\theta):=\tfrac12\theta(1+\theta)$ and
\[
 L_\theta:=L+2\theta\,u\cdot\nabla+\kappa(\theta)\,q,\qquad
 T_t^\theta f(x):=\mathbb E_x[e^{\theta W_t}f(X_t)] .
\]
Here \(W_t\) is the additive stochastic-integral functional defined in
\eqref{ellapp:eq:Wdef}--\eqref{ellapp:eq:Wadd}.
More precisely, the nonnegative kernel
\[
 T_t^\theta(x,E):=\mathbb E_x[e^{\theta W_t}\mathbf1_{\{X_t\in E\}}]
\]
induces the displayed operator by
\(T_t^\theta f(x)=\int f(y)T_t^\theta(x,dy)\) whenever the integral is
defined.  For a positive Borel weight \(V\) bounded away from zero, let
\[
 B_V
 :=\{f:\mathbb R^d\to\mathbb R\text{ Borel measurable}:
 \|f\|_V:=\sup_x|f(x)|/V(x)<\infty\}.
\]

\begin{definition}[admissible weight pair]\label{ellapp:def:tilt}
We call \((\mathcal W,\overline{\mathcal W})\) an
\emph{admissible weight pair at \(\theta\)} if
\(\mathcal W(x)\to\infty\) as \(|x|\to\infty\) and
\begin{equation}\label{ellapp:eq:weight}
 \mathcal W\in C^2(\mathbb R^d),\qquad
 \inf\mathcal W>0,\qquad \int\mathcal W\,d\mu<\infty,
\end{equation}
\begin{equation}\label{ellapp:eq:companion}
 \overline{\mathcal W}\in C^2(\mathbb R^d),\qquad
 \inf\overline{\mathcal W}>0,\qquad
 \frac{\overline{\mathcal W}(x)}{\mathcal W(x)}\longrightarrow0
 \quad\text{as }|x|\to\infty,\qquad
 \sup_{\mathbb R^d}
 \frac{L_\theta\overline{\mathcal W}}{\overline{\mathcal W}}<\infty,
\end{equation}
\begin{equation}\label{ellapp:eq:drift}
 \limsup_{|x|\to\infty}
 \frac{L_\theta\mathcal W}{\mathcal W}=-\infty.
\end{equation}
\end{definition}

After multiplying the weights by constants, properness of \(\mathcal W\)
together with \eqref{ellapp:eq:weight}--\eqref{ellapp:eq:drift}, except for
\(\mu(\mathcal W)<\infty\), gives the continuous-time weight and
generator conditions required in \cite[Assumption~4]{FerreRoussetStoltz2021},
applied here to \(L_\theta\).  The additional integrability condition is
used to pass from pointwise weighted estimates to stationary exponential
moments.  Lemma~\ref{ellapp:lem:tiltbasic}\textnormal{(a)} proves the
stopped It\^o identity identifying \(L_\theta\), and part~\textnormal{(b)}
proves that \(T_t^\theta\) is bounded on the standard weighted sup-space
\(B_{\mathcal W}\).

By local boundedness, \eqref{ellapp:eq:drift} is equivalent to
\begin{equation}\label{ellapp:eq:driftFL}
 L_\theta\mathcal W\le\gamma(\theta)\mathcal W-r_\theta\mathcal W,
 \qquad r_\theta\ge0,\qquad r_\theta(x)\to\infty,
\end{equation}
for some finite \(\gamma(\theta)\). Indeed, one may take
\(\gamma(\theta)=\sup_xL_\theta\mathcal W(x)/\mathcal W(x)\) and
\(r_\theta=\gamma(\theta)-L_\theta\mathcal W/\mathcal W\).
This is the standard Lyapunov drift form in
\cite{MeynTweedie1993,FerreRoussetStoltz2021}.

\begin{lemma}
\label{ellapp:lem:tiltbasic}
Under Assumptions~\ref{ellapp:a:E} and~\ref{ellapp:a:L}, the following
statements hold.
\begin{enumerate}\renewcommand{\labelenumi}{\textnormal{(\alph{enumi})}}
\item Define
$\tau_R=\inf\{t:|X_t|\ge R\}$. For every \(f\in C^2(\mathbb R^d)\), the following Itô identity holds up to \(\tau_R\):
\[
 d\bigl(e^{\theta W_t}f(X_t)\bigr)
 \ =\ e^{\theta W_t}\Bigl[(L_\theta f)(X_t)\,dt+\bigl(\theta f\,c+\nabla f\bigr)^T dM_t\Bigr] ;
\]
For bounded Borel $f$ on $B_R$, set
\[
 T_{t,R}^\theta f(x)
 :=\mathbb E_x[e^{\theta W_t}f(X_t)\mathbf1_{\{t<\tau_R\}}],
 \qquad x\in B_R.
\]
Then, for $f\in C_c^2(B_R)$,
\begin{equation}\label{ellapp:eq:killed-generator}
 T_{t,R}^\theta f-f
 =\int_0^tT_{s,R}^\theta L_\theta f\,ds,\qquad
 \lim_{t\downarrow0}\frac{T_{t,R}^\theta f-f}{t}=L_\theta f
\end{equation}
locally uniformly in \(B_R\).  Thus the generator of \(T_{t,R}^\theta\), viewed as a strongly continuous semigroup on \(C_0(B_R)\), agrees with \(L_\theta\) on \(C_c^2(B_R)\).
\item If $(\mathcal W,\overline{\mathcal W})$ satisfies
\eqref{ellapp:eq:weight}--\eqref{ellapp:eq:drift} for \(\theta\), then,
with \(\gamma(\theta),r_\theta\) as in \eqref{ellapp:eq:driftFL},
\begin{equation}\label{ellapp:eq:semibound}
 T_t^\theta \mathcal W\ \le\ e^{\gamma(\theta)t}\,\mathcal W,\qquad\text{hence}\qquad
 \|T_t^\theta\|_{B_{\mathcal W}}\ \le\ e^{\gamma(\theta)t}.
\end{equation}
The operators \((T_t^\theta)_{t\ge0}\) form a positive semigroup of bounded
operators on \(B_{\mathcal W}\).
Moreover,
\[
 \bar\Lambda(\theta)\ \le\ \gamma(\theta)\ <\ \infty,
 \qquad\text{and hence}\qquad \theta\in D.
 \]
\item For each fixed pair $(\mathcal W,\overline{\mathcal W})$, the set
of \(\theta\) for which \eqref{ellapp:eq:weight}--\eqref{ellapp:eq:drift}
hold is convex, hence an interval (possibly empty).
\end{enumerate}
\end{lemma}
\begin{proof}
\textnormal{(a)} Recall that $N_t=\int_0^tc^T\,dM_s$, so that $\langle N\rangle_t=\int_0^tq\,ds$ by $c^TAc=q$, and
$W_t=N_t+\tfrac12\langle N\rangle_t$ by \eqref{ellapp:eq:Wdef}.  The
It\^o product formula decomposes the differential to be computed as
\[
 d(e^{\theta W_t}f(X_t))
 =f(X_t)d(e^{\theta W_t})+e^{\theta W_t}df(X_t)
   +d[e^{\theta W},f(X)]_t.
\]
The three terms are
\begin{align*}
f(X_t)d(e^{\theta W_t})
 &=e^{\theta W_t}f(X_t)
   \{\theta c^TdM_t+\kappa(\theta)q\,dt\},\\
e^{\theta W_t}df(X_t)
 &=e^{\theta W_t}\{Lf(X_t)\,dt+\nabla f(X_t)^TdM_t\},\\
d[e^{\theta W},f(X)]_t
 &=e^{\theta W_t}\theta c^TA\nabla f(X_t)\,dt
   =2\theta e^{\theta W_t}u\cdot\nabla f(X_t)\,dt.
\end{align*}
Their sum is the stopped identity.  On each compact localization the stochastic integral is a
true martingale.  For \(f\in C_c^2(B_R)\), optional stopping and
Fubini give the first identity in \eqref{ellapp:eq:killed-generator}.  By uniform ellipticity, local regularity of the coefficients, and the smoothness of \(B_R\), the killed Feynman--Kac semigroup is strongly continuous on \(C_0(B_R)\), so
\(\|T_{t,R}^\theta f-f\|_\infty\to0\) as \(t\downarrow0\) for every
\(f\in C_0(B_R)\).  In particular,
\(L_\theta f\in C_0(B_R)\) for \(f\in C_c^2(B_R)\), and hence
\(T_{s,R}^\theta L_\theta f\to L_\theta f\) uniformly as
\(s\downarrow0\).  Dividing the integral identity by \(t\) and letting
\(t\downarrow0\)
gives the locally uniform generator limit.

\textnormal{(b)} For \eqref{ellapp:eq:semibound}, put
$Y_t:=e^{-\gamma(\theta)t}e^{\theta W_t}\mathcal W(X_t)$ and apply
\textnormal{(a)} with $f=\mathcal W\in C^2$:
$dY_t\le e^{-\gamma t}e^{\theta W_t}[-r_\theta \mathcal W\,dt+(\cdots)^TdM_t]$, so $Y$ is a nonnegative local
supermartingale (here $r_\theta\ge0$ is the only fact used), hence a
supermartingale by Fatou; therefore $\mathbb E_xY_t\le Y_0=\mathcal W(x)$, which gives the first inequality in
\eqref{ellapp:eq:semibound}. The second half follows from the first by positivity of the Feynman--Kac
semigroup: if $\|f\|_{\mathcal W}\le1$ then $|f|\le\mathcal W$ pointwise, so
$|T_t^\theta f|\le T_t^\theta|f|\le T_t^\theta\mathcal W\le e^{\gamma(\theta)t}\mathcal W$, i.e.\
$\|T_t^\theta f\|_{\mathcal W}\le e^{\gamma(\theta)t}$.
The semigroup identity now follows on \(B_{\mathcal W}\) from the Markov
property and the additive-functional identity \eqref{ellapp:eq:Wadd}.
Since
$\int\mathcal W\,d\mu<\infty$,
$\mathbb E_\mu e^{\theta W_t}=\int T_t^\theta1\,d\mu
\le e^{\gamma(\theta)t}\|1\|_{\mathcal W}\int\mathcal W\,d\mu$,
whence $\bar\Lambda(\theta)\le\gamma(\theta)$.
This proves \(\theta\in D\).

\textnormal{(c)} Fix a pair $(\mathcal W,\overline{\mathcal W})$. For each $x$,
$L_\theta \mathcal W/\mathcal W=(L\mathcal W)/\mathcal W+2\theta\,(u\!\cdot\!\nabla \mathcal W)/\mathcal W+\kappa(\theta)q$ is a
quadratic, hence convex, function of $\theta$: the coefficient of $\theta^2$ is $\tfrac12q\ge0$. (With
$\mathcal W=e^{\varepsilon\Psi}$ this reads
$\varepsilon L\Psi+\tfrac12\varepsilon^2\Gamma_\Psi+2\theta\varepsilon\,u\!\cdot\!\nabla\Psi+\kappa(\theta)q$.) So if
\eqref{ellapp:eq:driftFL} holds at $\theta_1,\theta_2$ with rates $r_{\theta_1},r_{\theta_2}$, then at
$\theta=\lambda\theta_1+(1-\lambda)\theta_2$ it holds with constant $\lambda\gamma_1+(1-\lambda)\gamma_2$ and
rate $\lambda r_{\theta_1}+(1-\lambda)r_{\theta_2}\to\infty$.
The same convexity calculation with $\overline{\mathcal W}$ shows that
$\sup L_\theta\overline{\mathcal W}/\overline{\mathcal W}<\infty$ is preserved between two such
endpoints; the ratio condition for \(\overline{\mathcal W}/\mathcal W\) in
\eqref{ellapp:eq:companion} is independent of $\theta$.  Thus the set of tilts for which this fixed pair is admissible is convex.
\end{proof}

\subsection{Long-time stability on a weighted supremum space}

We use the following standard spectral terminology.  A bounded operator
\(S\) on the real space \(B_{\mathcal W}\) is understood through its
complexification on
\[
 B_{\mathcal W}^{\mathbb C}
 :=\{f:\mathbb R^d\to\mathbb C:\|f\|_{\mathcal W}<\infty\}.
\]
Writing \(\operatorname{Spec}(S)\) for its spectrum, we set
\(r(S):=\sup\{|z|:z\in\operatorname{Spec}(S)\}\).  An eigenvalue is \emph{isolated} if it is an isolated point
of \(\operatorname{Spec}(S)\), and it is \emph{algebraically simple} if
\(\bigcup_{m\ge1}\ker(S-\lambda I)^m\) is one-dimensional.  A positive
measure \(\ell\), with \(\int\mathcal W\,d\ell<\infty\), is a \emph{left
eigenmeasure} at \(\lambda\) if
\(\int Sf\,d\ell=\lambda\int f\,d\ell\) for every
\(f\in B_{\mathcal W}\); a nonzero \(h\in B_{\mathcal W}\) satisfying
\(Sh=\lambda h\) is a \emph{right eigenfunction}.

\begin{theorem}[Ferr\'e--Rousset--Stoltz spectral theorem;
\protect{\cite[Lemmas~2--3]{FerreRoussetStoltz2021}}]
\label{ellapp:thm:FKH}
Let \(\mathcal W\ge1\) be bounded on compact sets.  Let \(Q(x,dy)\) be a
nonnegative kernel whose induced operator
\(Qf(x):=\int f(y)Q(x,dy)\) is bounded on \(B_{\mathcal W}\), and let
\((K_n)\) be increasing compact sets such that every compact subset of
\(\mathbb R^d\) is contained in some \(K_n\).  Suppose:
\begin{enumerate}\renewcommand{\labelenumi}{\textnormal{(F\arabic{enumi})}}
\item there are positive sequences \((\gamma_n)\) and \((b_n)\), with
\(\gamma_n\to0\), such that
\[
 Q\mathcal W\le\gamma_n\mathcal W+b_n\mathbf1_{K_n}
 \qquad(n\ge1);
\]
\item for every \(n\) there are \(\alpha_n>0\) and a probability
\(\eta_n\) such that
\[
 \inf_{x\in K_n}Q(x,\cdot)\ge\alpha_n\eta_n(\cdot),
\]
and, for every \(n_0\) and every nonnegative
\(\varphi\in B_{\mathcal W}\),
\[
 \eta_n(\varphi)=0\ \text{for all }n\ge n_0
 \quad\Longrightarrow\quad Q\varphi=0;
\]
\item for every \(n\) and every measurable \(\varphi\) bounded on \(K_n\),
\(Q(\varphi\mathbf1_{K_n})\) is continuous on \(K_n\).
\end{enumerate}
Then the spectral radius \(\lambda>0\) of \(Q\) is an eigenvalue, and \(Q\)
admits an eigenfunction
\(h\in B_{\mathcal W}\) such that \(h(x)>0\) everywhere.  With
\(\|h\|_{\mathcal W}=1\), the \(h\)-transform
\[
 Q_h\varphi:=\lambda^{-1}h^{-1}Q(h\varphi)
\]
is a Markov operator.  It has a unique invariant probability
\(\mu_h\), meaning \(\mu_hQ_h=\mu_h\), with
\(\mu_h(\mathcal W/h)<\infty\), and there are
\(C>0\) and \(\varrho\in(0,1)\) such that
\[
 \|Q_h^n\varphi-\mu_h(\varphi)\|_{\mathcal W/h}
 \le C\varrho^n
 \|\varphi-\mu_h(\varphi)\|_{\mathcal W/h}.
\]
\end{theorem}

We next establish the minorization and local-regularity properties of
\(T_\tau^\theta\).  Together with the admissible-weight conditions, these properties are used 
in Lemma~\ref{ellapp:lem:FRS-verify} to verify \textnormal{(F1)--(F3)}.

\begin{proposition}[minorization]\label{ellapp:prop:H2}
Under Assumptions~\ref{ellapp:a:E} and~\ref{ellapp:a:L}, fix
$\theta\in\mathbb R$, $\tau>0$, a compact $C$, and a closed Euclidean ball $B$ with
$C\subset\operatorname{int}B$. There is $m>0$ such that, with $\eta_B$ denoting normalized
Lebesgue measure on $B$,
$T_\tau^\theta\mathbf 1_E(x)\ge m\,\eta_B(E)$ for all $x\in C$ and all Borel $E$.
Consequently, along any increasing sequence of compact sets $(C_n)$ whose
union is \(\mathbb R^d\), the minorizing balls $(B_n)$ may be
chosen increasing with union \(\mathbb R^d\).
\end{proposition}
The proof is given in Appendix~\ref{ellapp:app:minorization-proof}.

\begin{proposition}[local regularity]\label{ellapp:prop:H3}
Under Assumptions~\ref{ellapp:a:E} and~\ref{ellapp:a:L}, let $\theta$ and
$(\mathcal W,\overline{\mathcal W})$ satisfy
\eqref{ellapp:eq:weight}--\eqref{ellapp:eq:drift}, and let
$\tau>0$. For every compact $K$ and bounded measurable $f$,
$T_\tau^\theta(f\mathbf1_K)$ is continuous on $\mathbb R^d$.
\end{proposition}
The proof is given in Appendix~\ref{ellapp:app:local-regularity-proof}.

The two weights control growth at infinity: the main weight provides arbitrarily strong negative drift, while the smaller companion weight controls the Feynman--Kac contribution from the remainder term.  Their vanishing ratio gives the weighted contraction in \textnormal{(F1)}.  Local ellipticity supplies
the minorization in \textnormal{(F2)} and, together with the weighted bound
needed to pass through localization, the regularity in \textnormal{(F3)}.
The additional condition \(\mu(\mathcal W)<\infty\) is used later for
stationary exponential moments.

\begin{lemma}[verification of the FRS hypotheses]
\label{ellapp:lem:FRS-verify}
Let \((\mathcal W,\overline{\mathcal W})\) be an admissible weight pair at
\(\theta\).  For every \(\tau>0\), the nonnegative kernel
\(Q=T_\tau^\theta\), whose induced operator is bounded on
\(B_{\mathcal W}\), satisfies \textnormal{(F1)--(F3)} of
Theorem~\ref{ellapp:thm:FKH}.
\end{lemma}

\begin{proof}
Multiplying \(\mathcal W\) by a positive constant does not change
\(B_{\mathcal W}\) or conditions
\eqref{ellapp:eq:weight}--\eqref{ellapp:eq:drift}, so we may assume
\(\mathcal W\ge1\).
Lemma~\ref{ellapp:lem:tiltbasic}\textnormal{(b)} shows that
\(T_\tau^\theta\) is bounded on \(B_{\mathcal W}\).
Choose a sequence \(0<a_n\uparrow\infty\), and set
\[
 d_n:=\sup_{x\in\mathbb R^d}
 \bigl(L_\theta\mathcal W(x)+a_n\mathcal W(x)\bigr)_+.
\]
For each fixed \(n\), condition \eqref{ellapp:eq:drift} implies that
\(\bigl(L_\theta\mathcal W(x)+a_n\mathcal W(x)\bigr)_+\) vanishes
outside a compact set depending on \(n\).  This expression is continuous,
so it is bounded on that compact set.  Hence \(d_n<\infty\), and
\[
 L_\theta\mathcal W\le-a_n\mathcal W+d_n.
\]
After multiplying the companion weight by a constant, assume
\(1\le\overline{\mathcal W}\), and put
\[
 c:=\max\left\{0,
 \sup_{x\in\mathbb R^d}
 \frac{L_\theta\overline{\mathcal W}(x)}
      {\overline{\mathcal W}(x)}\right\}<\infty.
\]
The nonnegative-supermartingale argument in
Lemma~\ref{ellapp:lem:tiltbasic}\textnormal{(b)}, applied to the companion
weight with this upper generator bound, gives
\(T_s^\theta1\le T_s^\theta\overline{\mathcal W}
\le e^{cs}\overline{\mathcal W}\).

Let \(\tau_R=\inf\{t:|X_t|\ge R\}\).  For fixed \(n\), apply the stopped
It\^o identity from Lemma~\ref{ellapp:lem:tiltbasic}\textnormal{(a)} to
\(e^{a_ns+\theta W_s}\mathcal W(X_s)\), and take expectations.  As
\(R\to\infty\), Fatou's lemma on the left and monotone convergence for the
nonnegative time integral give
\[
 e^{a_nt}T_t^\theta\mathcal W
 \le \mathcal W+d_n\int_0^t e^{a_ns}T_s^\theta1\,ds
 \le \mathcal W+d_n\overline{\mathcal W}
       \int_0^t e^{(a_n+c)s}\,ds.
\]
At \(t=\tau\), this gives
\begin{equation}\label{ellapp:eq:FRS-skeleton}
 T_\tau^\theta\mathcal W
 \le e^{-a_n\tau}\mathcal W+c_n\overline{\mathcal W},
\end{equation}
where
\[
 c_n:=d_n\int_0^\tau e^{-a_n(\tau-s)+cs}\,ds
 =\frac{d_n\bigl(e^{c\tau}-e^{-a_n\tau}\bigr)}{a_n+c}\ge0.
\]
The constants \(d_n\), and hence \(c_n\), may diverge with \(n\); no
uniform bound on them is used.
Since \(\overline{\mathcal W}/\mathcal W\to0\), choose increasing
compacts \(K_n\), each containing the closed Euclidean ball of radius \(n\),
so that
\(c_n\overline{\mathcal W}\le e^{-a_n\tau}\mathcal W\) on
\(K_n^c\).  With
\[
 \gamma_n:=2e^{-a_n\tau},
 \qquad b_n:=1+c_n\sup_{K_n}\overline{\mathcal W},
\]
where the additional constant ensures \(b_n>0\), equation
\eqref{ellapp:eq:FRS-skeleton} becomes
\[
 T_\tau^\theta\mathcal W
 \le\gamma_n\mathcal W+b_n\mathbf1_{K_n},
 \qquad \gamma_n\downarrow0,
\]
which is \textnormal{(F1)}.  The passage from the generator bound above to
this discrete-time drift estimate is the calculation in
\cite[Theorem~3, proof, Step~2, Eqs.~(35)--(39)]{FerreRoussetStoltz2021},
here applied to the tilted kernel \(T_\tau^\theta\).

For the compacts \((K_n)\) just chosen, Proposition~\ref{ellapp:prop:H2}
provides increasing minorizing balls \((B_n)\) that exhaust
\(\mathbb R^d\).  The proposition gives the minorization part of
\textnormal{(F2)} with
\(\eta_n\) equal to normalized Lebesgue measure on \(B_n\).  If
\(\varphi\ge0\) and \(\eta_n(\varphi)=0\) for all sufficiently large
\(n\), then \(\varphi=0\) Lebesgue almost everywhere.  The endpoint law of
the original diffusion has a Lebesgue density, and multiplication by the
strictly positive Feynman--Kac path weight preserves absolute continuity.
Thus \(T_\tau^\theta\varphi=0\), which is the irreducibility implication in
\textnormal{(F2)}.  Finally,
Proposition~\ref{ellapp:prop:H3} gives \textnormal{(F3)}.
\end{proof}

The following result is local in the tilt parameter.

\begin{lemma}[spectral input at an admissible tilt]
\label{ellapp:lem:key-spectral}
Let \(\theta\) and \((\mathcal W,\overline{\mathcal W})\) satisfy
\eqref{ellapp:eq:weight}--\eqref{ellapp:eq:drift}.
\begin{enumerate}\renewcommand{\labelenumi}{\textnormal{(\alph{enumi})}}
\item The limit
\[
 \Lambda(\theta)=\lim_{t\to\infty}\frac1t
 \log\mathbb E_\mu e^{\theta W_t}
\]
exists and is finite.  There are a strictly positive function
\(h_\theta\in C_{\mathrm{loc}}^{2,\alpha}\cap B_{\mathcal W}\) and a
positive finite Borel measure \(\boldsymbol\ell_\theta\) on
\(\mathbb R^d\) satisfying
\(\int\mathcal W\,d\boldsymbol\ell_\theta<\infty\), normalized
by \(\boldsymbol\ell_\theta(h_\theta)=1\), such that, for every \(s\ge0\),
\[
 T_s^\theta h_\theta=e^{s\Lambda(\theta)}h_\theta,
 \qquad
 (T_s^\theta)^*\boldsymbol\ell_\theta
 =e^{s\Lambda(\theta)}\boldsymbol\ell_\theta.
\]
Thus \(h_\theta\) and \(\boldsymbol\ell_\theta\) are respectively a right
eigenfunction and a left eigenmeasure for every \(T_s^\theta\).
Moreover, \(r(T_s^\theta)=e^{s\Lambda(\theta)}\) for every \(s>0\).
For every \(s>0\), this eigenvalue is isolated and algebraically simple.

\item The normalized semigroup converges in the weighted norm:
\[
 \lim_{t\to\infty}
 \bigl\|e^{-t\Lambda(\theta)}T_t^\theta f
       -h_\theta\boldsymbol\ell_\theta(f)\bigr\|_{\mathcal W}=0
\qquad(f\in B_{\mathcal W}).
\]
In particular, for every \(x\in\mathbb R^d\),
\[
 \lim_{t\to\infty}\frac1t\log\mathbb E_xe^{\theta W_t}
 =\Lambda(\theta).
\]

\item
The probability measure
\(\nu_\theta(dx):=h_\theta(x)\boldsymbol\ell_\theta(dx)\) is invariant for
the Markov semigroup given by the Doob \(h\)-transform
\[
\widehat P_s^\theta f
 :=e^{-s\Lambda(\theta)}h_\theta^{-1}T_s^\theta(h_\theta f).
\]

\item
If the same pair \((\mathcal W,\overline{\mathcal W})\) works throughout an
open interval \(U\subseteq\mathbb R\), then
\(\Lambda\) is convex and real-analytic on \(U\).
\end{enumerate}
\end{lemma}

\begin{proof}

Step 1. Skeleton and continuous time.
Fix $\tau>0$ and set $Q=T_\tau^\theta$.
Lemma~\ref{ellapp:lem:FRS-verify} and Theorem~\ref{ellapp:thm:FKH}
give $\lambda=r(Q)>0$, a strictly positive eigenfunction
$h=h_\theta\in B_{\mathcal W}$ with $\|h\|_{\mathcal W}=1$, and an
invariant probability $\pi_h$ for
$Q_h=\lambda^{-1}h^{-1}Q(h\,\cdot)$, with
$\pi_h(\mathcal W/h)<\infty$.
Put $\ell=\boldsymbol\ell_\theta=h^{-1}\pi_h$ and $\Pi f=h\ell(f)$.
Then $\ell(h)=1$, $\ell(Qf)=\lambda\ell(f)$ and
$\ell(\mathcal W)<\infty$; since $\inf\mathcal W>0$, $\ell$ is a finite
Borel measure. Conjugating the geometric convergence of $Q_h$ by $h$
gives the operator-norm estimate
\begin{equation}\label{ellapp:eq:rank-one-skeleton}
 \|\lambda^{-n}Q^n-\Pi\|_{\mathcal W}\le C\varrho^n,
 \qquad n\ge1,\quad 0<\varrho<1.
\end{equation}
Indeed, $\|hg\|_{\mathcal W}=\|g\|_{\mathcal W/h}$, and the
centering operator is bounded in the latter space.
Since $\Pi^2=\Pi$ and $Q\Pi=\Pi Q=\lambda\Pi$, the operator
$N=\lambda^{-1}Q-\Pi$ satisfies $\Pi N=N\Pi=0$ and
$N^n=\lambda^{-n}Q^n-\Pi$. Thus $r(N)<1$, so $\lambda$ is isolated
and algebraically simple, with Riesz projection $\Pi$.

Every $T_s^\theta$ commutes with $Q$, hence with its norm-limit projection $\Pi$. On its positive one-dimensional range $T_s^\theta$ acts by a positive measurable multiplicative scalar, necessarily $e^{as}$ with $a=\tau^{-1}\log\lambda$. Thus $T_s^\theta h=e^{as}h$ and $\ell T_s^\theta=e^{as}\ell$. For $t=n\tau+r$, $0\le r<\tau$, one has $e^{-at}T_t^\theta-\Pi=e^{-ar}T_r^\theta(\lambda^{-n}Q^n-\Pi)$. The uniform bound for $0\le r<\tau$ in \eqref{ellapp:eq:semibound} transfers the exponential estimate \eqref{ellapp:eq:rank-one-skeleton} to continuous time, without requiring strong continuity on the weighted Borel space.

For any $s>0$, set $N_s=e^{-as}T_s^\theta-\Pi$.
The preceding projection identities give
$N_s^n=e^{-ans}T_{ns}^\theta-\Pi$, hence $r(N_s)<1$.
On $\operatorname{Ran}\Pi\oplus\ker\Pi$, this proves that
$r(T_s^\theta)=e^{as}$ and that this eigenvalue is isolated and
algebraically simple for every $s>0$.

Taking $f=1$ in the operator convergence, then evaluating at $x$ or
integrating against $\mu$, gives
\[
 e^{-at}T_t^\theta1(x)\longrightarrow h(x)\ell(1)>0,
 \qquad e^{-at}\mu(T_t^\theta1)
 \longrightarrow\mu(h)\ell(1)>0,
\]
where $\mu(\mathcal W)<\infty$ justifies the integration.
Thus $a=\Lambda(\theta)$, proving the SCGF and convergence assertions.
Finally, $h\ell$ is a probability measure and is invariant for the
Doob semigroup, since
$e^{-as}\ell(T_s^\theta(hf))=\ell(hf)$ for bounded $f$.

Step 2. Regularity.
For a smooth bounded exhaustion $D_m$ with exit times $\sigma_m$, let
\[
 u_m(t,x)=\mathbb E_x[e^{\theta W_t}h(X_t)\mathbf1_{\{t<\sigma_m\}}].
\]
The initial datum $h$ is bounded on each $D_m$, and
$0\le u_m(t,x)\le\|h\|_{\mathcal W}e^{\gamma(\theta)t}\mathcal W(x)$.
Nonexplosion gives $u_m\uparrow T_t^\theta h$. On each fixed compact space-time cylinder contained in $(0,\infty)\times\mathbb R^d$, the preceding weighted bound provides a uniform local $L^\infty$ bound for $u_m$. Since the coefficients of $L_\theta$ are locally H\"older continuous and uniformly elliptic on compact sets, the interior parabolic Schauder estimates used in the proof of Proposition~\ref{ellapp:prop:H3} in Appendix~\ref{ellapp:app:local-regularity-proof} apply with constants independent of $m$. Passing these estimates to the limit at $t=\tau$, where $T_\tau^\theta h=\lambda h$, gives $h\in C_{\mathrm{loc}}^{2,\alpha}$.

Passing the localized parabolic equation to the limit on positive-time
cylinders also gives
\[
 v(t,x):=T_t^\theta h(x)=e^{t\Lambda(\theta)}h(x),\qquad
 \partial_t v=L_\theta v\quad(t>0).
\]
Consequently \(L_\theta h=\Lambda(\theta)h\).  This local PDE argument
does not require strong continuity on the weighted Borel supremum space.
Also, if $k_\tau^{\theta,\mu}>0$ is the kernel density relative to $\mu$,
the identity $\ell Q=\lambda\ell$ and Tonelli's theorem give
\[
 \ell(dy)=\lambda^{-1}
 \left(\int k_\tau^{\theta,\mu}(x,y)\,\ell(dx)\right)\mu(dy),
\]
whose density is positive $\mu$-almost everywhere.

Step 3. Analyticity.
For complex \(z\) with \(\operatorname{Re}z\in U\), define \(T_\tau^z f(x):=\mathbb E_x[e^{zW_\tau}f(X_\tau)]\).
Suppose the pair works on the open interval $U$, and choose
$[a_0,b_0]\subset U$.
For $0<\delta<(b_0-a_0)/2$,
$a_0+\delta\le\operatorname{Re}z\le b_0-\delta$ and $n\ge0$,
the elementary bounds
\[
 |w|^n\le n!\delta^{-n}e^{\delta|w|},\qquad
 e^{\operatorname{Re}z\,w+\delta|w|}
 \le e^{a_0w}+e^{b_0w}
\]
give, with $A_n(z)f(x)=\mathbb E_x[W_\tau^n e^{zW_\tau}f(X_\tau)]$,
\[
 \|A_n(z)\|_{\mathcal W}
 \le n!\delta^{-n}
 \bigl(e^{\gamma(a_0)\tau}+e^{\gamma(b_0)\tau}\bigr).
\]
Hence $T_\tau^{z+\zeta}=\sum_{n\ge0}\zeta^n A_n(z)/n!$
converges in operator norm for $|\zeta|<\delta$, proving norm
holomorphy on $a_0<\operatorname{Re}z<b_0$ in the single space
$B_{\mathcal W}$.
At each real $\theta_0\in(a_0,b_0)$, the isolated simple eigenvalue
$e^{\tau\Lambda(\theta_0)}$ and its Riesz projection thus have local
holomorphic extensions by
\cite[Ch.~VII, \S1, Theorems~1.7--1.8]{Kato1980}.
Norm continuity and spectral separation identify this branch with
the Perron eigenvalue on the nearby real interval. Its local logarithm
proves real-analyticity of $\Lambda$ on $U$.
Convexity follows from H\"older's inequality.
\end{proof}

\subsection{Construction of admissible weights}\label{ellapp:sec:H1}

\begin{proposition}[exponential weights generated by \texorpdfstring{\(\Psi\)}{Psi}]\label{ellapp:prop:H1}
Under Assumptions~\ref{ellapp:a:E} and~\ref{ellapp:a:L}, let
\(\mathcal W=e^{\varepsilon\Psi}\) with
\(0<\varepsilon<\beta_*\), and fix \(\theta\in\mathbb R\). Set
\[
 B(\theta,\varepsilon)
 :=\kappa(\theta)
   +\frac{\theta^2\varepsilon}{2(\beta_*-\varepsilon)}.
\]
Then, outside a compact set,
\begin{equation}\label{ellapp:eq:H1}
 \frac{L_\theta\mathcal W}{\mathcal W}
 \le-\varepsilon H+B(\theta,\varepsilon)q.
\end{equation}
Consequently, for every \(\theta\in(-1,0)\) and every
\(0<\varepsilon<\beta_*(1+\theta)\), the pair
\((e^{\varepsilon\Psi},1)\) is admissible throughout a neighbourhood
of \(\theta\).
\end{proposition}
\begin{proof}
The tilted chain rule and Assumption~\ref{ellapp:a:L} give
\[
 \frac{L_\theta\mathcal W}{\mathcal W}
 \le-\varepsilon H
   -\frac{\varepsilon(\beta_*-\varepsilon)}2\Gamma_\Psi
   +|\theta|\varepsilon\sqrt{q\Gamma_\Psi}
   +\kappa(\theta)q,
\]
where \(2|u\cdot\nabla\Psi|\le\sqrt{q\Gamma_\Psi}\).
Young's inequality bounds the third term by
\(\varepsilon(\beta_*-\varepsilon)\Gamma_\Psi/2
+\theta^2\varepsilon q/[2(\beta_*-\varepsilon)]\), proving
\eqref{ellapp:eq:H1}.
For \(-1<\theta<0\),
\[
 B(\theta,\varepsilon)
 =\frac{\theta[\beta_*(1+\theta)-\varepsilon]}
        {2(\beta_*-\varepsilon)}<0
 \quad\text{if }\varepsilon<\beta_*(1+\theta).
\]
The same strict inequality holds on a neighbourhood contained in
\((-1,0)\). There, \eqref{ellapp:eq:H1} gives the main drift, while
\(L_\xi1=\kappa(\xi)q\le0\) gives the companion bound.
Properness of \(\Psi\) and
Lemma~\ref{ellapp:lem:integrability}\textnormal{(a)} give the remaining
weight conditions.
\end{proof}

\begin{lemma}[joint interpolation of weights and tilts]
\label{ellapp:lem:joint-interpolation}
Let \(U\subseteq\mathbb R^d\) be open, let \(h_1,h_0\in C^2(U)\)
be strictly positive, and let \(\theta_1,\theta_0\in\mathbb R\) and
\(0<s<1\). Set \(\xi=s\theta_1+(1-s)\theta_0\) and
\(w=h_1^sh_0^{1-s}\). Then, pointwise on \(U\),
\begin{align}
 \frac{L_\xi w}{w}
 &=s\frac{L_{\theta_1}h_1}{h_1}
   +(1-s)\frac{L_{\theta_0}h_0}{h_0}\notag\\
 &\quad-\frac{s(1-s)}2
 \left|\nabla\log\frac{h_1}{h_0}
       +2(\theta_1-\theta_0)A^{-1}u\right|_A^2\notag\\
 &\le s\frac{L_{\theta_1}h_1}{h_1}
   +(1-s)\frac{L_{\theta_0}h_0}{h_0},
 \label{ellapp:eq:joint-interpolation}
\end{align}
where \(|z|_A^2=z^TAz\).
\end{lemma}
\begin{proof}
For \(f\in C^2(U)\), the chain rule and \(q=4u^TA^{-1}u\) give
\[
 e^{-f}L_\vartheta e^f
 =Lf+\tfrac12|\nabla f+2\vartheta A^{-1}u|_A^2+\vartheta q/2.
\]
Apply this identity with \(f=s\log h_1+(1-s)\log h_0\) and
\(\vartheta=\xi\), and expand the weighted square to obtain
\eqref{ellapp:eq:joint-interpolation}.
\end{proof}

The next construction combines the exponential weights at negative
tilts with a resolvent at a larger positive tilt. It gives a common
weight pair near every nonnegative interior tilt without using a
prior convergence result near zero.

\begin{proposition}[resolvent construction at nonnegative interior tilts]\label{ellapp:thm:converse}
Under Assumptions~\ref{ellapp:a:E} and~\ref{ellapp:a:L}, suppose
\(e_p<\infty\). For every \(\theta\in[0,\theta_+)\), there is a pair
\((\mathcal W,\overline{\mathcal W})\) that is admissible, in the sense
of Definition~\ref{ellapp:def:tilt}, throughout a neighbourhood of
\(\theta\).
\end{proposition}

Resolvent constructions of positive supersolutions are used in
\cite[Section~3]{KontoyiannisMeyn2003}. We combine this construction with
the H\"older interpolation argument in the proof of
\cite[Lemma~C.1]{KontoyiannisMeyn2005}, writing its generator form to
include the tilt-dependent drift.
Whereas the cited interpolation argument establishes convexity of the
log-spectral radius, here it yields a common Lyapunov weight pair on a
neighbourhood of each nonnegative interior tilt.

\begin{proof}
Fix \(0\le\theta<\theta_+\), choose
\(\theta'\in(\theta,\theta_+)\), and take
\(\lambda>\max\{\bar\Lambda(\theta'),0\}\).

Step 1: the resolvent solution.
Put \(F_t(x):=T_t^{\theta'}1(x)=\mathbb E_xe^{\theta'W_t}\) and define
\[
 h(x):=\int_0^\infty e^{-\lambda t}F_t(x)\,dt.
\]
Since \(W_t=N_t+\frac12\langle N\rangle_t\), the process
\(Z_t:=e^{-W_t}=\mathcal E(-N)_t\) is a positive local martingale
under every \(P_x\). Thus \(0<\mathbb E_xZ_t\le1\), and Jensen's
inequality for \(z\mapsto z^{-\theta'}\) gives
\(F_t(x)=\mathbb E_xZ_t^{-\theta'}\ge
(\mathbb E_xZ_t)^{-\theta'}\ge1\), with extended expectations allowed.
In particular,
\begin{equation}\label{ellapp:eq:Fge1}
 F_t(x)\ge1.
\end{equation}
The semigroup property, initially for extended nonnegative values,
therefore yields \(F_{t+s}=T_t^{\theta'}F_s\ge F_t\).
Choose \(\lambda'\in(\bar\Lambda(\theta'),\lambda)\).
The limsup bound and monotonicity give
\(\mu(F_t)\le Ce^{\lambda't}\) for every \(t\ge0\), after increasing
\(C\). Here \(\lambda'>0\), since \eqref{ellapp:eq:Fge1} implies
\(\bar\Lambda(\theta')\ge0\).

Let \(\tau_R\) be the exit time from \(B_R\) and put
\(F_t^R(x)=\mathbb E_x[e^{\theta'W_t}\mathbf1_{\{t<\tau_R\}}]\).
It solves \(\partial_tF=L_{\theta'}F\) in \(B_R\) and increases to
\(F_t\). Fix \(x\), \(t>2\) and \(R>|x|+3\), and use the cylinder
\[
 Q=B(x,2)\times(t-2,t+2),\qquad
 Q_-=B(x,1)\times(t-1,t),\quad
 Q_+=B(x,1)\times(t+1,t+2).
\]
Write \(L_{\theta'}=\widetilde L_{\theta'}+V_{\theta'}\), with
\(\widetilde L_{\theta'}=L+2\theta'u\cdot\nabla\) and
\(V_{\theta'}=\kappa(\theta')q\), and let
\(M=\sup_{B(x,2)}|V_{\theta'}|\).
Let \(F^0\) solve the zero-potential equation on \(Q\) with the same
data as \(F^R\) on its full parabolic boundary, including the lateral
boundary. The stopped Feynman--Kac formula gives
\(e^{-4M}F^0\le F^R\le e^{4M}F^0\).
Applying \cite[Theorem~1]{Chen2017} to \(F^0\) on \(Q_-\) and
\(Q_+\), and taking the endpoint-time limits by continuity, yields
\[
 F_t^R(x)\le C_x\inf_{y\in B(x,1)}F_{t+1}^R(y)
 \le\frac{C_x}{\mu(B(x,1))}\mu(F_{t+1})
 \le C_x'e^{\lambda't}.
\]

Here the earlier-time upper bound is compared with a later-time lower bound on a fixed spatial cylinder. The constants depend on local coefficient and potential bounds, not on the killing radius or the time translation; they are uniform for $x$ in a compact set $K$. First send $R$ to infinity. Only then use $F_t\le F_3$ for $t\le2$: monotonicity in time holds for the full positive-tilt moment, not in general for the killed moment. Thus $F_t(x)\le C_K e^{\lambda't}$; Tonelli gives $\mu(h)<\infty$, while $F_t\ge1$ gives $h\ge1/\lambda$.

Set \(h_R=\int_0^\infty e^{-\lambda t}F_t^R\,dt\), so
\(0<h_R\uparrow h\). For \(\phi\in C_c^\infty(B_R)\), integration
of the parabolic equation gives
\[
 \int\phi\,dx-e^{-\lambda T}\int F_T^R\phi\,dx
 =\int_0^T e^{-\lambda t}\int
 F_t^R(\lambda\phi-L_{\theta'}^*\phi)\,dx\,dt.
\]
The local exponential bound makes the boundary term
\(O(e^{-(\lambda-\lambda')T})\). Letting \(T\to\infty\) proves
\((\lambda-L_{\theta'})h_R=1\) distributionally.
Interior elliptic regularity for locally bounded distributional
solutions first gives \(h_R\in W^{2,p}_{\rm loc}\) for finite \(p\). Choosing \(p>d\) and applying Sobolev embedding, followed by the interior Schauder estimate \cite[Theorem~6.2]{GilbargTrudinger2001} gives, on fixed bounded domains
\(U\Subset V\Subset\mathbb R^d\),
\[
 \|h_R\|_{C^{2,\alpha}(U)}
 \le C_{U,V}\bigl(\|h_R\|_{C^0(V)}+1\bigr)
 \le C_{U,V}\bigl(\sup_V h+1\bigr),
\]
where \(C_{U,V}\) is independent of sufficiently large \(R\) with
\(V\Subset B_R\). Local compactness in \(C^2\), monotonicity
\(h_R\uparrow h\), and passage of the uniform \(\alpha\)-H\"older bounds
to the limit yield
\begin{equation}\label{ellapp:eq:supersol}
 h\in C^{2,\alpha}_{\rm loc},\qquad
 (\lambda-L_{\theta'})h=1,\qquad
 \frac{L_{\theta'}h}{h}=\lambda-\frac1h\le\lambda.
\end{equation}

Step 2: interpolation with exponential weights.
We use the joint interpolation inequality of
Lemma~\ref{ellapp:lem:joint-interpolation}.

Fix
\[
 s=\frac{2\theta+1}{2\theta'+1}\in(0,1),\qquad
 0<a_2<a_1<\beta_*/4,\qquad v_i=e^{a_i\Psi}.
\]
For \(\eta\in[-3/4,-1/4]\), the coefficient
\(B(\eta,a_i)\) in \eqref{ellapp:eq:H1} is negative, so
\(L_\eta v_i/v_i\le-a_iH\) outside a common compact set.
Define the fixed weights and interval
\[
 \mathcal W_i=h^se^{(1-s)a_i\Psi},\qquad
 \mathcal J=\left(\theta-\frac{1-s}{4},\theta+\frac{1-s}{4}\right).
\]
For \(\xi\in \mathcal J\), set
\(\eta_\xi=(\xi-s\theta')/(1-s)\in(-3/4,-1/4)\).
Apply Lemma~\ref{ellapp:lem:joint-interpolation} with
\((h_1,\theta_1)=(h,\theta')\) and
\((h_0,\theta_0)=(v_i,\eta_\xi)\). By \eqref{ellapp:eq:supersol},
outside that compact set,
\[
 \sup_{\xi\in \mathcal J}\frac{L_\xi\mathcal W_i}{\mathcal W_i}
 \le s\lambda-(1-s)a_iH\longrightarrow-\infty.
\]
On the compact set the same quotients are uniformly bounded, by local
regularity and boundedness of \(\mathcal J\). Take
\(\mathcal W=\mathcal W_1\) and
\(\overline{\mathcal W}=\mathcal W_2\). Their ratio is
\(e^{-(1-s)(a_1-a_2)\Psi}\to0\), and \(h\ge1/\lambda\) and
properness of \(\Psi\) give positive lower bounds and properness.
Finally, H\"older's inequality and
Lemma~\ref{ellapp:lem:integrability}\textnormal{(a)} give
\[
 \mu(\mathcal W_i)
 \le\mu(h)^s\mu(e^{a_i\Psi})^{1-s}<\infty.
\]
Thus the same pair is admissible for every \(\xi\in \mathcal J\), including
a two-sided neighbourhood of zero when the target is \(\theta=0\).
\end{proof}

\subsection{Principal eigenvalue and the SCGF}

The local spectral result can now be combined across the moment-growth domain.

\begin{lemma}[global SCGF]\label{ellapp:lem:scgf-global}
Under Assumptions~\ref{ellapp:a:E} and~\ref{ellapp:a:L}, suppose
\(e_p<\infty\).  The SCGF exists and is finite, convex, and real-analytic on
\[
 \operatorname{int}D=(-1-\theta_+,\theta_+),
\]
and satisfies \(\Lambda(\theta)=\Lambda(-1-\theta)\) there. Moreover,
for every \(z\in\mathbb R^d\) and every \(\theta\in(-1,\theta_+)\),
\[
 \lim_{t\to\infty}\frac1t\log\mathbb E_ze^{\theta W_t}
 =\Lambda(\theta).
\]
\end{lemma}

\begin{proof}
For \(\theta\in(-1,0)\), Proposition~\ref{ellapp:prop:H1}
gives a common admissible pair on a neighbourhood of \(\theta\).
For \(\theta\in[0,\theta_+)\), Proposition~\ref{ellapp:thm:converse}
gives such a pair, including at zero when \(\theta_+>0\).
If \(\theta_+=0\), the negative interval already covers
\((-1,\theta_+)\). Thus Lemma~\ref{ellapp:lem:key-spectral} gives the
stationary SCGF, its real-analyticity, and the same limit under every
\(P_z\) throughout \((-1,\theta_+)\). The local limits agree on
overlaps because they are limits of the same stationary moments.

Lemma~\ref{ellapp:lem:fr} identifies the finite-time stationary moments
at \(\theta\) and \(-1-\theta\). It transfers existence, finiteness,
and real-analyticity to \((-1-\theta_+,0)\). The two intervals overlap
and cover \(\operatorname{int}D=(-1-\theta_+,\theta_+)\), also when
\(\theta_+=0\). The same identity gives the symmetry, and H\"older's
inequality gives convexity.
\end{proof}

\begin{corollary}[SCGF slopes]\label{ellapp:cor:slopes}
Under Assumptions~\ref{ellapp:a:E} and~\ref{ellapp:a:L}, suppose
\(0\in\operatorname{int}D\), and \(q\not\equiv0\).
Then
\[
 \Lambda'(0)=e_p>0,\qquad \Lambda'(-1)=-e_p,\qquad I(e_p)=0.
\]
Moreover, \(\Lambda'\) is strictly increasing on \(\operatorname{int}D\)
and has range \((x_-,x_+)\), where \(x_-=-x_+\).
\end{corollary}
\begin{proof}
Lemma~\ref{ellapp:lem:scgf-global} gives real analyticity, convexity,
and the Gallavotti--Cohen identity; zero is an interior point by hypothesis.
Since \(q\ge0\) is continuous and not identically zero, and \(\mu\) has a strictly positive
density, \(e_p>0\).
Choose \(h>0\) so small
that \([-h,h]\subset\operatorname{int}D\).  For all sufficiently large
\(t\), the exponential moments at \(\pm h\) are finite, and convexity gives
the secant bounds
\[
 \frac{\Lambda_t(0)-\Lambda_t(-h)}h
 \le \Lambda_t'(0)\le
 \frac{\Lambda_t(h)-\Lambda_t(0)}h .
\]
Moreover, differentiation of the finite-time moment at zero and
Lemma~\ref{ellapp:lem:ep} give
\[
 \Lambda_t'(0)=t^{-1}\mathbb E_\mu W_t=e_p.
\]
First let \(t\to\infty\)
and then \(h\downarrow0\); differentiability of \(\Lambda\) at zero yields
\[
\Lambda'(0)=e_p.
\]
Since
\(0\in\operatorname{int}D\), reflection puts \(-1\) in the same interior.
Differentiating the Gallavotti--Cohen identity at \(-1\)
gives \(\Lambda'(-1)=-\Lambda'(0)\), so \(\Lambda\) is not affine.
If \(\Lambda'\) took the same value at two distinct points, convexity
would make \(\Lambda\) affine between them.  Then \(\Lambda''\) would vanish
on an open interval; real analyticity would make it vanish throughout
\(\operatorname{int}D\), contradicting the preceding two derivative values.
Thus \(\Lambda'\) is strictly increasing on
\(\operatorname{int}D\).  Differentiating the reflection identity gives
\(\Lambda'(-1-\theta)=-\Lambda'(\theta)\).  Hence, with
\[
 x_-:=\lim_{\theta\downarrow-1-\theta_+}\Lambda'(\theta)=-x_+,
\]
its range is \((x_-,x_+)\).

Finally, Jensen's inequality gives \(\bar\Lambda(\theta)\ge\theta e_p\)
for every \(\theta\), and \(\bar\Lambda(0)=0\).  The defining conjugate
therefore satisfies \(I(e_p)=0\).
\end{proof}

\subsection{Verification of the sufficient conditions}\label{ellapp:sec:verification-proofs}

\begin{proof}[Proof of Theorem~\ref{ellapp:prop:QH-inputs}]
First, Lemma~\ref{ellapp:lem:integrability}\textnormal{(b)} gives
\(\mu(H)<\infty\). Enlarge the compact set so that \(H>0\) outside it.
Local boundedness of \(q\) and \(q\le C_qH\) off this compact set give
\(\mu(q)<\infty\), hence \(e_p<\infty\).

Next, fix \(0<\varepsilon<\beta_*\), and set
\(\mathcal W=e^{\varepsilon\Psi}\).
Lemma~\ref{ellapp:lem:integrability}\textnormal{(a)} gives
\(\mu(\mathcal W)<\infty\), and properness of \(\Psi\) gives
\(\inf\mathcal W>0\).
Since \(B(0,\varepsilon)=0\), choose \(r>0\) such that
\(C_q\sup_{|\xi|\le r}B(\xi,\varepsilon)_+<\varepsilon/2\).
Equation~\eqref{ellapp:eq:H1} and \(B(\xi,\varepsilon)q\le B(\xi,\varepsilon)_+C_qH\) give
\(L_\xi\mathcal W/\mathcal W\le-\varepsilon H/2\) outside a compact
set, uniformly for \(|\xi|\le r\). Local boundedness therefore yields
\(L_\xi\mathcal W\le C\mathcal W\) everywhere with one constant \(C\).
The nonnegative local-supermartingale argument in the proof of
Lemma~\ref{ellapp:lem:tiltbasic}\textnormal{(b)} gives
\(T_t^\xi\mathcal W\le e^{Ct}\mathcal W\).
Consequently,
\[
 \mathbb E_\mu e^{\xi W_t}
 \le\frac{\mu(\mathcal W)}{\inf\mathcal W}e^{Ct}
 \qquad(|\xi|\le r).
\]
Thus \(\bar\Lambda(\xi)\le C<\infty\) for \(|\xi|\le r\), proving
\(0\in\operatorname{int}D\).
In particular, $\bar\Lambda(r)<\infty$ with $r>0$, so Theorem ~\ref{ellapp:rem:abstract} applies.
\end{proof}

\begin{proof}[Proof of Corollary~\ref{ellapp:cor:boundedq}]
Since \(H\to\infty\), boundedness of \(q\) implies
Assumption~\ref{ellapp:a:QH}.  The LDP under both stationary and fixed initial conditions, and its fluctuation symmetry
therefore follow directly from Theorem~\ref{ellapp:prop:QH-inputs}.  It remains
to prove the assertions for all real tilts.

Fix a pair \((\Psi,H)\) satisfying
Assumption~\ref{ellapp:a:L}. Choose
\[
 \mathcal W=e^{\varepsilon\Psi},\qquad
 \overline{\mathcal W}=1,\qquad
 0<\varepsilon<\beta_*,
\]
and put \(q_{\max}:=\sup_{\mathbb R^d}q<\infty\).  The tilted-generator
estimate \eqref{ellapp:eq:H1} gives, for every fixed \(\theta\),
\[
 \frac{L_\theta\mathcal W}{\mathcal W}
 \le-\varepsilon H+B(\theta,\varepsilon)q
 \le-\varepsilon H+|B(\theta,\varepsilon)|q_{\max}
 \longrightarrow-\infty.
\]
Also
\(L_\theta1=\kappa(\theta)q\) is bounded,
\(\overline{\mathcal W}/\mathcal W\to0\), and
\(\int\mathcal W\,d\mu<\infty\) by
Lemma~\ref{ellapp:lem:integrability}\textnormal{(a)}.  Hence the same weight pair is admissible for every \(\theta\in\mathbb R\).

Lemma~\ref{ellapp:lem:key-spectral} consequently gives a finite real-analytic
SCGF \(\Lambda\) on \(\mathbb R\); in particular, \(D=\mathbb R\).
The LDP under \(P_x\) for every \(x\) has already been supplied by
Theorem~\ref{ellapp:prop:QH-inputs}.
\end{proof}

\section{Lower bounds by bounded-domain exponential tilting}\label{ellapp:sec:steep}

Throughout this section we work under the assumptions of Theorem~\ref{ellapp:rem:abstract}. We obtain local large-deviation lower bounds by normalizing the bounded-domain Feynman-Kac weights into exponentially tilted path measures. These yield lower bounds at every slope of the corresponding principal Dirichlet eigenvalue, for both the stationary law and every fixed initial state. Letting the bounding balls increase to \(\mathbb R^d\) recovers the interior slopes of the SCGF. When the right endpoint of the moment-growth domain is finite and non-steep, the Dirichlet eigenvalues diverge as the domains expand for each fixed tilt beyond that endpoint. This supplies the tilts needed for the affine tails.
The divergence argument reuses the negative-tilt weights and joint interpolation identity of Section~\ref{ellapp:sec:H1}, together with recurrence of the original diffusion and compactly supported stationary truncations.

Observation-time-dependent exponential tilting yields affine-tail lower
bounds for Gaussian quadratic functionals
\cite[Section~3.1]{BrycDembo1997} and sharp tail asymptotics for the energy
functional used in fractional Ornstein--Uhlenbeck estimation
\cite[Section~4.2]{BercuCoutinSavy2011}.
Related arguments give full LDPs for quadratic functionals and entropy
production of discrete-time stable Gauss--Markov chains, including
non-steep cases and dependence on Gaussian initial laws and quadratic
boundary terms \cite{ZamparoSemeraro2023}.
These arguments use tilts approaching a finite domain boundary as the
observation time grows, together with Gaussian quadratic-form estimates
or explicit cumulant asymptotics.
Here the interior spectral limit and divergence of the Dirichlet
eigenvalues for tilts beyond the right endpoint select a tilt for each
sufficiently large bounded domain.  We first take the long-time limit with that domain
and tilt fixed, and then enlarge the domain to recover the affine cost.

\subsection{Exponential tilting and interior spectral approximation}

Let $B_m=\{x\in\mathbb R^d:|x|<m\}$ and
$\tau_m=\inf\{t\ge0:X_t\notin B_m\}$, with $\tau_m=0$ when
$X_0\notin B_m$.  We use the killed semigroup $T_{t,m}^\theta$
of Lemma~\ref{ellapp:lem:tiltbasic}\textnormal{(a)}, with $R=m$.
For $\theta\in\mathbb R$, recall
\[
 L_\theta=L+2\theta u\cdot\nabla+\kappa(\theta)q,
 \qquad \kappa(\theta)=\tfrac12\theta(1+\theta).
\]
Write $\lambda_m(\theta)$ for the principal Dirichlet eigenvalue of
$L_\theta$ on $B_m$.  Its positive right eigenfunction is denoted by
$h_{m,\theta}$; its normalization will be specified when needed.
For $P=P_\mu$, or $P=P_z$ with $z\in B_m$, put
\begin{align}
 G_{t,m}^{\theta,P}
 &:=\mathbb E_P[e^{\theta W_t};\ t<\tau_m],\notag\\
 \frac{dQ_{t,m}^{\theta,P}}{dP}
 &:=\frac{e^{\theta W_t}\mathbf1_{\{t<\tau_m\}}}
          {G_{t,m}^{\theta,P}}.
 \label{ellapp:eq:dirichlet-Gibbs}
\end{align}
Both measures are restricted to
$\mathcal F_0^t=\sigma(X_s:0\le s\le t)$.
Lemma~\ref{ellapp:lem:tiltbasic}\textnormal{(a)} identifies
\[
 G_{t,m}^{\theta,P_z}=T_{t,m}^\theta1(z),\qquad
 G_{t,m}^{\theta,P_\mu}=\int_{B_m}T_{t,m}^\theta1\,d\mu.
\]
Here $N_t=\int_0^t c(X_s)^T\,dM_s$ is the martingale defined in
Section~\ref{ellapp:sec:model}, with
$\langle N\rangle_t=\int_0^tq(X_s)\,ds$ and
$W_t=N_t+\tfrac12\langle N\rangle_t$.
The stochastic exponential associated with $\theta N$ stopped at
$\tau_m$ is a true martingale on each finite interval by Novikov's
criterion, since $q$ is bounded on $\overline B_m$.
Writing $e^{\theta W_t}$ on $\{t<\tau_m\}$ as this exponential
times $\exp\{\kappa(\theta)\int_0^tq(X_s)\,ds\}$ gives
\[
 0<G_{t,m}^{\theta,P}
 \le \exp\!\left\{\max\{\kappa(\theta),0\}\,t\sup_{B_m}q\right\}
 <\infty.
\]
Here positivity follows from the positive survival probability from
each point of $B_m$, and also $\mu(B_m)>0$ for the stationary law.
Thus \eqref{ellapp:eq:dirichlet-Gibbs} defines a probability measure. \(Q_{t,m}^{\theta,P}\) is the normalized path-space counterpart of the killed Feynman--Kac semigroup \(T_{t,m}^\theta\).
It is the bounded-domain version of the path measure in
\cite[Eqs.~(20)--(26)]{ChetriteTouchette2015Variational}.
We establish its concentration and lower bound directly.

\begin{lemma}[bounded-domain exponential-tilting lower bounds]
\label{ellapp:lem:dirichlet-gibbs}
For every $m$, the function $\lambda_m$ is convex and real-analytic
on $\mathbb R$.  Fix $\theta\in\mathbb R$, set
$y=\lambda_m'(\theta)$, and let $P$ be either of the initial laws
specified above.  Then
\[
 \lim_{t\to\infty}t^{-1}\log G_{t,m}^{\theta,P}
 =\lambda_m(\theta),\qquad
 W_t/t\longrightarrow y\quad\hbox{in }Q_{t,m}^{\theta,P}\hbox{-probability}.
\]
For every $\delta>0$,
\begin{equation}\label{ellapp:eq:dirichlet-lower}
 \liminf_{t\to\infty}t^{-1}
 \log P\{|W_t/t-y|<\delta\}
 \ge\lambda_m(\theta)-\theta y-|\theta|\delta.
\end{equation}
\end{lemma}
\begin{proof}
Fix $m$. By Lemma~\ref{ellapp:lem:tiltbasic}\textnormal{(a)},
$T_{t,m}^\theta$ is the Dirichlet semigroup of $L_\theta$ on $B_m$.
On this smooth bounded ball the coefficients are bounded and the
principal part is uniformly elliptic. Standard Dirichlet spectral
theory \cite[\S4.1, Proposition~2.4, and Remark~3.6]{AEG2020}
therefore gives, for every real $\theta$, a simple leading eigenvalue
$\lambda_m(\theta)$ and a positive eigenfunction $h_{m,\theta}$,
normalized so that
\[
 e^{-t\lambda_m(\theta)}T_{t,m}^\theta1
 \longrightarrow h_{m,\theta}
 \quad\text{uniformly on }B_m.
\]
Here classical parabolic regularization at positive times
\cite[Ch.~3, \S\S2--3 and~7]{Friedman1964} makes
$T_{t,m}^\theta:L^2(B_m)\to C_0(B_m)$ bounded for each $t>0$.
Together with the semigroup property, this upgrades the spectral limit
to uniform convergence and permits the initial function $1\in L^2(B_m)$.
This is the bounded-domain counterpart of the long-time asymptotic in
Lemma~\ref{ellapp:lem:key-spectral}\textnormal{(b)}.
Evaluating at $z$, or integrating over $B_m$ against $\mu$, gives
\[
 e^{-t\lambda_m(\theta)}G_{t,m}^{\theta,P}\longrightarrow
 \begin{cases}
 h_{m,\theta}(z)>0,&P=P_z,\\
 \displaystyle\int_{B_m}h_{m,\theta}\,d\mu>0,&P=P_\mu.
 \end{cases}
\]
Thus $t^{-1}\log G_{t,m}^{\theta,P}\to\lambda_m(\theta)$.
The Dirichlet realizations have common domain $H^2(B_m)\cap H_0^1(B_m)$
and depend polynomially on $\theta$; analytic perturbation of the simple
eigenvalue \cite[Ch.~VII, \S1, Theorems~1.7--1.8]{Kato1980} gives real
analyticity. Convexity follows from H\"older's inequality for $G$.

We now use the change-of-measure argument in
\cite[proof of Theorem~2.3.6(b)]{DemboZeitouni1998}.
Write $Q=Q_{t,m}^{\theta,P}$ and
$y=\lambda_m'(\theta)$. For every $s\in\mathbb R$,
\[
 \mathbb E_Q e^{sW_t}
 =\frac{G_{t,m}^{\theta+s,P}}{G_{t,m}^{\theta,P}},\qquad
 \lim_{t\to\infty}\frac1t\log\mathbb E_Q e^{sW_t}
 =\lambda_m(\theta+s)-\lambda_m(\theta).
\]
For every $\varepsilon>0$ and sufficiently small $s>0$, the exponential
Markov inequality and differentiability give, for both choices of sign,
\[
 \limsup_{t\to\infty}\frac1t
 \log Q\{\pm(W_t/t-y)\ge\varepsilon\}
 \le\lambda_m(\theta\pm s)-\lambda_m(\theta)
       \mp sy-s\varepsilon<0.
\]
Hence $W_t/t\to y$ in $Q$-probability.
For $A_t=\{|W_t/t-y|<\delta\}$, inversion of the density on the survival
event yields
\[
 P(A_t)\ge
 G_{t,m}^{\theta,P}\mathbb E_Q[e^{-\theta W_t}\mathbf1_{A_t}]
 \ge G_{t,m}^{\theta,P}e^{-t(\theta y+|\theta|\delta)}Q(A_t).
\]
Since $Q(A_t)\to1$, taking logarithms and dividing by $t$ proves
\eqref{ellapp:eq:dirichlet-lower}.
\end{proof}

All limits in this lemma are taken with $m$ and $\theta$ fixed.
The family $Q_{t,m}^{\theta,P}$ need not be consistent as $t$ varies;
its normalization is performed separately on each finite interval.

The next lemma connects the bounded-domain spectra to the full-space
SCGF of Section~\ref{ellapp:sec:arch}.  The eigenvalue and derivative limits will be used to select the
tilts and determine the limiting costs. The lemma also gives the
fixed-start SCGF lower bound in Section~\ref{ellapp:sec:main-proof}.

\begin{lemma}[interior Dirichlet exhaustion]
\label{ellapp:lem:dirichlet-interior}
For every $\theta\in\operatorname{int}D$,
\begin{equation}\label{ellapp:eq:dirichlet-interior}
 \lambda_m(\theta)\uparrow\Lambda(\theta),\qquad
 \lambda_m'(\theta)\longrightarrow\Lambda'(\theta).
\end{equation}
For every $m$ and every $\theta\in\mathbb R$, one also has
\begin{equation}\label{ellapp:eq:dirichlet-GC}
 \lambda_m(\theta)=\lambda_m(-1-\theta).
\end{equation}
In particular, for every $\theta\in\operatorname{int}D$, put
$y=\Lambda'(\theta)$. For $P=P_\mu$ or $P=P_z$ with any fixed
$z\in\mathbb R^d$, and every $\varepsilon>0$,
\[
 \liminf_{t\to\infty}\frac1t
 \log P\{|W_t/t-y|<\varepsilon\}
 \ge\Lambda(\theta)-\theta y=-I(y).
\]
\end{lemma}
\begin{proof}
For every real $\theta$, domain monotonicity
\cite[Proposition~2.2(iii); arXiv v5 numbering]{BerestyckiRossi2013v5} makes
$\lambda_m(\theta)$ nondecreasing in $m$.  The cited convention is
for $-L_\theta$, so its inequalities have the opposite sign.
The result requires only local coefficient bounds and local uniform
ellipticity, both supplied by Assumption~\ref{ellapp:a:E}.

First fix $\theta\in(-1,\theta_+)$.  Lemma~\ref{ellapp:lem:dirichlet-gibbs}
and the comparison
\[
 G_{t,m}^{\theta,P_\mu}
 =\mathbb E_\mu[e^{\theta W_t};\ t<\tau_m]
 \le\mathbb E_\mu e^{\theta W_t}
\]
give $\lambda_m(\theta)\le\Lambda(\theta)$.
Thus
\[
 \lambda_m(\theta)\uparrow\lambda_*\in\mathbb R,
 \qquad \lambda_*\le\Lambda(\theta).
\]
The domain-exhaustion theorem
\cite[Proposition~2.2(iv)--(v); arXiv v5 numbering]{BerestyckiRossi2013v5} gives a positive
global eigenfunction at this finite limit.  For this argument, renormalize the positive eigenfunctions so that \(h_{m,\theta}(0)=1\).  Local Harnack and Schauder estimates
\cite[Theorems~8.20 and~6.2]{GilbargTrudinger2001}, with constants
uniform on each fixed compact set, give a subsequence
$(h_{m_k,\theta})$, with $m_k\to\infty$, converging in
$C^2_{\rm loc}$ to $g\in C^{2,\alpha}_{\rm loc}$ with
$g>0$, $g(0)=1$, and $L_\theta g=\lambda_*g$.

It remains to prove $\lambda_*\ge\Lambda(\theta)$.
The admissible weights constructed in Section~\ref{ellapp:sec:H1}
allow us to use the eigenfunction $h_\theta$ and left eigenmeasure
$\boldsymbol\ell_\theta$ of Lemma~\ref{ellapp:lem:key-spectral},
together with its spectral convergence in part~\textnormal{(b)}.
Since $L_\theta g=\lambda_*g$, the drift term in the It\^o identity
of Lemma~\ref{ellapp:lem:tiltbasic}\textnormal{(a)} vanishes for
$e^{\theta W_t-\lambda_*t}g(X_t)$.  This is a nonnegative local
martingale because $g>0$, hence a supermartingale.  Therefore
\[
 T_t^\theta g\le e^{t\lambda_*}g.
\]
Take $f=g\wedge1$. Since $f$ is a bounded Borel function and
$\inf\mathcal W>0$, it belongs to $B_{\mathcal W}$.
Moreover, $f>0$ and $\boldsymbol\ell_\theta$ is a nonzero finite
positive measure, so $\boldsymbol\ell_\theta(f)>0$. For any fixed $x$,
Lemma~\ref{ellapp:lem:key-spectral}\textnormal{(b)} gives
\[
 e^{-t\Lambda(\theta)}T_t^\theta f(x)
 \longrightarrow h_\theta(x)\boldsymbol\ell_\theta(f)>0.
\]
On the other hand, positivity and $f\le g$ give
\[
 0\le e^{-t\Lambda(\theta)}T_t^\theta f(x)
 \le e^{-t(\Lambda(\theta)-\lambda_*)}g(x).
\]
If $\lambda_*<\Lambda(\theta)$, the right-hand side tends to zero,
a contradiction. Hence $\lambda_*=\Lambda(\theta)$ on $(-1,\theta_+)$.

To extend this limit to the whole interior of the moment-growth domain, we use time reversal.
For each $t>0$, the event $A_{t,m}:=\{t<\tau_m\}$ is invariant under
$r_t$, since the path stays in $B_m$ throughout $[0,t]$.
Using the almost-sure antisymmetry \eqref{ellapp:eq:Wanti} in the reversal
and the density identity in Lemma~\ref{ellapp:lem:ep},
we obtain, for every real $\theta$,
\[
 G_{t,m}^{\theta,P_\mu}
 =\mathbb E_{P_\mu^-}[e^{-\theta W_t}\mathbf1_{A_{t,m}}]
 =\mathbb E_{P_\mu}[e^{(-1-\theta)W_t}\mathbf1_{A_{t,m}}]
 =G_{t,m}^{-1-\theta,P_\mu}.
\]
Lemma~\ref{ellapp:lem:dirichlet-gibbs} then gives
\eqref{ellapp:eq:dirichlet-GC} for every real $\theta$.
For any remaining $\theta\in\operatorname{int}D$, the reflected
parameter $-1-\theta$ lies in $(-1,\theta_+)$. Thus the two symmetries give
\[
 \lambda_m(\theta)=\lambda_m(-1-\theta)
 \longrightarrow\Lambda(-1-\theta)=\Lambda(\theta).
\]
This covers $\operatorname{int}D=(-1-\theta_+,\theta_+)$, since
$0\in\operatorname{int}D$ implies $\theta_+>0$.

Finally, fix $\theta\in\operatorname{int}D$ and choose $\varepsilon>0$
with $[\theta-\varepsilon,\theta+\varepsilon]\subset\operatorname{int}D$.
Convexity from Lemma~\ref{ellapp:lem:dirichlet-gibbs} gives
\[
 \frac{\lambda_m(\theta)-\lambda_m(\theta-\varepsilon)}{\varepsilon}
 \le\lambda_m'(\theta)
 \le\frac{\lambda_m(\theta+\varepsilon)-\lambda_m(\theta)}{\varepsilon}.
\]
Let $m\to\infty$ using $\lambda_m(\xi)\to\Lambda(\xi)$ at
$\xi=\theta,\theta\pm\varepsilon$, and then let $\varepsilon\downarrow0$.
Differentiability of $\Lambda$ gives
$\lambda_m'(\theta)\to\Lambda'(\theta)$.

For the local lower bound, fix $y=\Lambda'(\theta)$ and
$\varepsilon>0$, and take $0<r<\varepsilon/2$.
Put $y_m=\lambda_m'(\theta)$. For all sufficiently large $m$,
$|y_m-y|<\varepsilon/2$; for $P=P_z$, also require $m>|z|$.
Then
\[
 \{|W_t/t-y_m|<r\}\subset\{|W_t/t-y|<\varepsilon\}.
\]
Applying \eqref{ellapp:eq:dirichlet-lower} with $m$ fixed yields
\[
 \liminf_{t\to\infty}\frac1t\log P\{|W_t/t-y|<\varepsilon\}
 \ge\lambda_m(\theta)-\theta y_m-|\theta|r.
\]
Let $m\to\infty$ and then $r\downarrow0$, with $\varepsilon$ fixed.
The resulting bound is $\Lambda(\theta)-\theta y=-I(y)$, where the
last equality follows from convexity of $\bar\Lambda$ and
$y=\Lambda'(\theta)$ at the interior parameter $\theta$.
\end{proof}

\subsection{Dirichlet eigenvalues and affine-tail lower bounds}

We next show that the Dirichlet eigenvalues tend to infinity as the balls
exhaust the space whenever the tilt lies beyond the right endpoint of
the moment-growth domain.

Combined with convexity, the next proposition forces the bounded-domain
derivatives just beyond $\theta_+$ to exceed any fixed right-tail
target, and hence makes the required tilts available.

\begin{proposition}[Dirichlet eigenvalues beyond the right endpoint]
\label{ellapp:prop:dirichlet-exterior}
If $\theta_+<\infty$, then, for every $\theta>\theta_+$,
\[
 \lambda_m(\theta)\longrightarrow+\infty\qquad(m\to\infty).
\]
This conclusion does not require finiteness of $\Lambda_+$ or $x_+$.
\end{proposition}
\begin{proof}
Suppose $\lambda_m(\theta)\uparrow\lambda_*<\infty$ for some
$\theta>\theta_+$. As in the local Harnack--Schauder argument in the
proof of Lemma~\ref{ellapp:lem:dirichlet-interior}, normalize
$h_{m,\theta}(0)=1$ and extract a subsequence converging in $C^2_{\rm loc}$
to $g\in C^{2,\alpha}_{\rm loc}$ with $g>0$ and
$L_\theta g=\lambda_*g$. Fix $\theta'\in(\theta_+,\theta)$ and put
\[
 \eta=\frac{\theta'}\theta,\qquad
 b_*=\frac{1+\eta}{2}\in(\eta,1),\qquad
 k=\frac{\eta b_*}{b_*-\eta},\qquad
 \frac{\eta}{b_*}+\frac\eta k=1.
\]
We need only the two moments $\mu(g^{b_*})$ and $\mu(g^{-k})$ to be finite.
Indeed, the stopped It\^o identity of
Lemma~\ref{ellapp:lem:tiltbasic}\textnormal{(a)} makes
$e^{\theta W_t-\lambda_*t}g(X_t)$ a nonnegative local martingale,
hence a supermartingale, so $T_t^\theta g\le e^{\lambda_*t}g$.
Writing $p=\eta/(1-\eta)$, H\"older's inequality cancels the terminal
factor $g(X_t)$:
\begin{align*}
 T_t^{\theta'}1(x)
 &=\mathbb E_x\big[(e^{\theta W_t}g(X_t))^\eta
                         (g(X_t)^{-p})^{1-\eta}\big]\\
 &\le e^{\eta\lambda_*t}g(x)^\eta
                         [P_tg^{-p}(x)]^{1-\eta}.
\end{align*}
Apply H\"older under $\mu$ with exponents $b_*/\eta$ and $b_*/(b_*-\eta)$.
Since $r_H=b_*(1-\eta)/(b_*-\eta)=1+\eta>1$ and $p r_H=k$, Jensen's inequality and
stationarity give $\mu[(P_tg^{-p})^{r_H}]\le\mu(P_tg^{-k})=\mu(g^{-k})$.
Consequently, once the two moments are finite,
\[
 \mu(T_t^{\theta'}1)
 \le e^{\eta\lambda_*t}
       \mu(g^{b_*})^{\eta/b_*}\mu(g^{-k})^{\eta/k}.
\]

We establish both moments with one common integrable weight.
After adding a constant, assume $\Psi\ge0$, and choose a single
\[
 0<\varepsilon<\min\left\{\theta\beta_*,
                         \frac{(1-b_*)\beta_*}{b_*+k}\right\}.
\]
First we obtain the lower bound $ge^{\varepsilon\Psi}\ge c>0$.
The function $F=(ge^{\varepsilon\Psi})^{1/(2\theta+1)}$ interpolates
$g$ at tilt $\theta$ and $e^{\varepsilon\Psi/(2\theta)}$ at tilt $-1/2$
to tilt zero. Since $\varepsilon/(2\theta)<\beta_*/2$,
Proposition~\ref{ellapp:prop:H1} and
Lemma~\ref{ellapp:lem:joint-interpolation} give
\[
 \frac{LF(x)}{F(x)}
 \le\frac{\lambda_*-\varepsilon H(x)}{2\theta+1}\le0
 \quad\text{outside a sufficiently large closed ball }C.
\]
By recurrence of the original diffusion, established in
Appendix~\ref{ellapp:app:invariant-density-proof}, its hitting time
$\sigma_C$ is almost surely finite. For $x\notin C$, localize the
positive supermartingale $F(X_{t\wedge\sigma_C})$ at exits from larger
balls, and then use Fatou's lemma and nonexplosion to obtain
\[
 F(x)\ge\mathbb E_xF(X_{\sigma_C})\ge\min_CF>0.
\]
Together with the minimum on $C$, this proves the claimed lower bound.
Rescaling $g$, we may therefore assume $ge^{\varepsilon\Psi}\ge1$.

Set
\[
 w=g^{b_*} e^{(b_*+k)\varepsilon\Psi}.
\]
The choice of its exponential factor gives
$wg^k=(ge^{\varepsilon\Psi})^{b_*+k}\ge1$, and hence
\[
 w\ge g^{b_*},\qquad w\ge g^{-k},\qquad
 w\ge e^{k\varepsilon\Psi}\longrightarrow\infty
 \quad(|x|\to\infty).
\]
Put $a=(b_*+k)\varepsilon/(1-b_*)<\beta_*$.
Proposition~\ref{ellapp:prop:H1} at tilt zero gives
$Le^{a\Psi}/e^{a\Psi}\le-aH$ outside a compact set.
Apply Lemma~\ref{ellapp:lem:joint-interpolation} to $g$ at $\theta$
and $e^{a\Psi}$ at zero to obtain
\begin{equation}\label{ellapp:eq:exterior-weight-drift}
 \frac{L_{b_*\theta}w}{w}
 \le b_*\lambda_*-(b_*+k)\varepsilon H
 \longrightarrow-\infty\qquad(|x|\to\infty).
\end{equation}
Thus $L_{b_*\theta}w\le-w+B$ globally for a finite $B\ge0$.
Use the smooth increasing concave truncations $\chi_R$ of the proof of
Lemma~\ref{ellapp:lem:integrability}\textnormal{(a)}, with $\chi_R'=1$ on $[0,R]$,
$\chi_R'=0$ on $[2R,\infty)$, and $0\le\chi_R'\le1$.
Since $w$ is proper, $f_R:=\chi_R(w)-\chi_R(2R)$ belongs to $C_c^2(\mathbb R^d)$. Stationarity and $\operatorname{div}(\rho u)=0$, applied to $f_R$, give
\[
 \int L\chi_R(w)\,d\mu=0,\qquad
 \int u\cdot\nabla\chi_R(w)\,d\mu=0.
\]
Writing $\Gamma_w:=\nabla w^TA\nabla w$, the chain rule and $L_{b_*\theta}=L+2b_*\theta u\cdot\nabla+\kappa(b_*\theta)q$ imply
\begin{align*}
 \int\chi_R'(w)L_{b_*\theta}w\,d\mu
 &=\kappa(b_*\theta)\int\chi_R'(w)qw\,d\mu
   -\frac12\int\chi_R''(w)\Gamma_w\,d\mu\ge0.
\end{align*}
All these integrands have compact support. The sign uses $b_*\theta>0$, $q\ge0$, $\chi_R'\ge0$ and $\chi_R''\le0$. Combining this with $L_{b_*\theta}w\le-w+B$ gives
\[
0\le\int\chi_R'(w)L_{b_*\theta}w\,d\mu
\le-\int\chi_R'(w)w\,d\mu+B,
\]
yielding
\[
 \int_{\{w\le R\}}w\,d\mu\le B.
\]
Monotone convergence now gives $\mu(w)\le B<\infty$.
This proves both required moments.
The preceding H\"older estimate therefore becomes
\[
 \mathbb E_\mu e^{\theta'W_t}
 =\mu(T_t^{\theta'}1)\le\mu(w)e^{\eta\lambda_*t},
\]
because $\eta/b_*+\eta/k=1$.
Thus $\bar\Lambda(\theta')\le\eta\lambda_*<\infty$, contradicting
\(\theta'>\theta_+=\sup D\).
\end{proof}

\noindent\textit{Convex selection of boundary tilts.}
When \(\theta_+,\Lambda_+,x_+<\infty\), the interior derivative
convergence of Lemma~\ref{ellapp:lem:dirichlet-interior} and the exterior
divergence of Proposition~\ref{ellapp:prop:dirichlet-exterior} give, for
each \(y\ge x_+\) and all sufficiently large \(m\), tilts satisfying
\[
 \lambda_m'(\theta_m)=y,\qquad \theta_m\to\theta_+,\qquad
 \theta_my-\lambda_m(\theta_m)\to\theta_+y-\Lambda_+.
\]
The eigenvalue limit, and hence the cost limit, follows by fixing \(0<\theta_0<\theta_+\) and squeezing \(\lambda_m(\theta_m)\) between \(\lambda_m(\theta_0)\) and
\(\lambda_m(\theta_0)+y(\theta_m-\theta_0)\), then letting
\(m\to\infty\) and \(\theta_0\uparrow\theta_+\).

We apply Lemma~\ref{ellapp:lem:dirichlet-gibbs} with the domain and tilt fixed before
letting $m\to\infty$.

\begin{lemma}[finite non-steep endpoint lower bounds]
\label{ellapp:lem:key-endpoint}
Suppose that
\[
 \theta_+<\infty,\qquad \Lambda_+<\infty,\qquad x_+<\infty.
\]
Then, with $x_-=-x_+$,
\[
 I(y)=\theta_+y-\Lambda_+\quad(y\ge x_+),\qquad
 I(y)=(-1-\theta_+)y-\Lambda_+\quad(y\le x_-).
\]
For every $y\ge x_+$ or $y\le x_-$, every open neighbourhood $G$ of
$y$, and $P=P_\mu$ or $P=P_z$ with any $z\in\mathbb R^d$,
\[
 \liminf_{t\to\infty}t^{-1}\log P\{W_t/t\in G\}\ge-I(y).
\]
\end{lemma}
\begin{proof}
Step 1: select the tilts and prove their convergence.
Fix $y\ge x_+$ and let $P=P_\mu$ or $P=P_z$, with $z$ fixed.
In the latter case we use only balls with $m>|z|$.
Since $0\in\operatorname{int}D$, we have $\theta_+>0$;
finiteness of $\theta_+$ excludes $q\equiv0$.
Corollary~\ref{ellapp:cor:slopes} therefore applies.
Choose constants $\theta_L\in(0,\theta_+)$ and $\theta_R>\theta_+$,
independent of $m$. They will give a fixed interval in which to select
the tilts $\theta_m$.
Lemma~\ref{ellapp:lem:dirichlet-interior} gives
\[
 \lambda_m'(\theta_L)\longrightarrow\Lambda'(\theta_L)<x_+\le y.
\]
Convexity, interior exhaustion at zero, and
Proposition~\ref{ellapp:prop:dirichlet-exterior} give
\[
 \lambda_m'(\theta_R)
 \ge\frac{\lambda_m(\theta_R)-\lambda_m(0)}{\theta_R}
 \longrightarrow+\infty.
\]
Choose $m_0$ so that $\lambda_m'(\theta_L)<y<\lambda_m'(\theta_R)$
for every $m\ge m_0$, with $m_0>|z|$ when $P=P_z$.
For each fixed $m\ge m_0$, continuity of $\lambda_m'$ supplies a root
$\theta_m\in(\theta_L,\theta_R)$ of $\lambda_m'(\theta_m)=y$;
choose one such root.

We now prove convergence of this sequence. For each fixed
$0<\varepsilon<\theta_+$, the same interior and exterior derivative
bounds give, for all sufficiently large $m$,
\[
 \lambda_m'(\theta_+-\varepsilon)<y
       <\lambda_m'(\theta_++\varepsilon).
\]
Monotonicity of $\lambda_m'$ forces the already chosen $\theta_m$
into $(\theta_+-\varepsilon,\theta_++\varepsilon)$. Hence
\begin{equation}\label{ellapp:eq:dirichlet-tail-selection}
 \theta_m\longrightarrow\theta_+,\qquad
 \lambda_m'(\theta_m)=y.
\end{equation}
The strict inequality on the interior side also holds when $y=x_+$,
so this construction includes the closed endpoint.

Step 2: identify the limiting cost.
Recall from Definition~\ref{ellapp:def:scgf} that
\[
 I(y)=\sup_{\theta\in D}\{\theta y-\bar\Lambda(\theta)\}.
\]
Since $\Lambda'(\theta)<x_+\le y$ throughout $\operatorname{int}D$,
the function $\theta y-\Lambda(\theta)$ is increasing there and has
supremum $\theta_+y-\Lambda_+$.
If an endpoint belongs to $D$, convexity of $\bar\Lambda$ implies that
its value there is at least the corresponding one-sided interior limit.
Consequently, the endpoint cannot increase the supremum of
$\theta y-\bar\Lambda(\theta)$.
Thus $I(y)=\theta_+y-\Lambda_+$.

It remains to identify the limit of $\lambda_m(\theta_m)$.
Convexity and the bounded-domain symmetry
\eqref{ellapp:eq:dirichlet-GC} make $\lambda_m$ nondecreasing on
$[-1/2,\infty)$. Fix $\theta_0\in(0,\theta_+)$.
For all sufficiently large $m$, we have $\theta_m>\theta_0$, so
monotonicity of $\lambda_m'$ and $\lambda_m'(\theta_m)=y$ give
\[
 0\le\lambda_m(\theta_m)-\lambda_m(\theta_0)
 =\int_{\theta_0}^{\theta_m}\lambda_m'(s)\,ds
 \le y(\theta_m-\theta_0).
\]
By Lemma~\ref{ellapp:lem:dirichlet-interior},
$\lambda_m(\theta_0)\to\Lambda(\theta_0)$.
First letting $m\to\infty$ at fixed $\theta_0$, and then letting
$\theta_0\uparrow\theta_+$, the bounds squeeze
$\lambda_m(\theta_m)$ to $\Lambda_+$. Consequently,
\begin{equation}\label{ellapp:eq:dirichlet-tail-cost}
 \lambda_m(\theta_m)\longrightarrow\Lambda_+,\qquad
 \theta_my-\lambda_m(\theta_m)
 \longrightarrow\theta_+y-\Lambda_+=I(y).
\end{equation}
Reflection of the defining supremum using
Lemma~\ref{ellapp:lem:fr} gives $I(-y)=I(y)+y$,
which also proves the stated left-tail affine formula.

Step 3: apply the probability bound and reflect.
Fix an open neighbourhood $G$ of $y$ and choose $\delta>0$ such that
$(y-\delta,y+\delta)\subset G$.
For each fixed, sufficiently large $m$,
Lemma~\ref{ellapp:lem:dirichlet-gibbs} gives
\[
 \liminf_{t\to\infty}t^{-1}\log P\{W_t/t\in G\}
 \ge\lambda_m(\theta_m)-\theta_my-|\theta_m|\delta.
\]
After this long-time limit with $m$ and $\theta_m$ fixed, let
$m\to\infty$ and then $\delta\downarrow0$.
Equations~\eqref{ellapp:eq:dirichlet-tail-selection}
and~\eqref{ellapp:eq:dirichlet-tail-cost} give the bound $-I(y)$.

For the left tail, set $\theta_m^-=-1-\theta_m$.
The bounded-domain symmetry \eqref{ellapp:eq:dirichlet-GC} gives
$\lambda_m'(\theta_m^-)=-y$ and
$\theta_m^-(-y)-\lambda_m(\theta_m^-)
 =\theta_my-\lambda_m(\theta_m)+y\to I(-y)$.
Since $\theta_m^-\to-1-\theta_+$ is finite, the same exponential-tilting argument proves the left-tail lower bound under both initial laws,
including the endpoint.
\end{proof}

\section{Proof of the abstract main theorem}\label{ellapp:sec:main-proof}

This section proves Theorem~\ref{ellapp:rem:abstract} under the stationary
law and from every fixed initial state.

\subsection{The G\"artner--Ellis theorem}

The proof of Theorem~\ref{ellapp:rem:abstract} uses the G\"artner--Ellis theorem
after the SCGF has been identified on $\operatorname{int}D$.  Since $D$ may
have finite endpoints and $\Lambda$ need not be steep, we use the following
version formulated on an open convergence interval.  It gives the global upper bound and the lower bound at exposed points generated by interior
tilts.  The bounded-domain exponential tilting argument of Section~\ref{ellapp:sec:steep} supplies the remaining lower bounds at finite non-steep endpoints.

\begin{definition}[exposed points; \protect{\cite[Def.~2.3.3]{DemboZeitouni1998}}]
\label{def:exposed-D-set}
For convex lower semicontinuous \(I:\mathbb R\to[0,+\infty]\), a point
\(x\) with \(I(x)<\infty\) is exposed by \(\theta\in\mathbb R\) if
\(I(y)>I(x)+\theta(y-x)\) for every \(y\ne x\).
For an open interval \(\mathcal J\), write \(\mathcal X_{\mathcal J}\) for the set of points
exposed by some \(\theta\in \mathcal J\).
\end{definition}

\begin{definition}[steepness;
  \protect{\cite[Def.~2.3.5]{DemboZeitouni1998}}]
When the SCGF is differentiable on \(\operatorname{int}D\), it is
\emph{steep} if
\(|\Lambda'(\theta)|\to\infty\) as \(\theta\) approaches either finite
endpoint of \(D\) from the interior, and \emph{non-steep} otherwise.
\end{definition}

\begin{theorem}[G\"artner--Ellis on a convergence interval]
\label{ellapp:thm:GE}
Let \(\mathcal J\subseteq\mathbb R\) be an open interval containing \(0\), let
\((\mathfrak m_t)_{t>0}\) be probability measures on \(\mathbb R\), and
define
\[
 \Gamma_t(\theta):=\frac1t\log\int_{\mathbb R}e^{t\theta x}\,
 d\mathfrak m_t(x).
\]
Assume that
\(\Gamma(\theta):=\lim_{t\to\infty}\Gamma_t(\theta)\) exists and is finite
for every \(\theta\in \mathcal J\), and set
\[
 \mathcal I_{\mathcal J}(x):=\sup_{\theta\in \mathcal J}\{\theta x-\Gamma(\theta)\}.
\]
Let \(\mathcal X_{\mathcal J}\) be the set of exposed points of \(\mathcal I_{\mathcal J}\) exposed by some \(\theta\in\mathcal J\).
Then \(\mathcal I_{\mathcal J}\) is a good convex
rate function and:
\begin{enumerate}\renewcommand{\labelenumi}{\textnormal{(\alph{enumi})}}
\item for every closed \(F\subset\mathbb R\),
\[
 \limsup_{t\to\infty}\frac1t\log\mathfrak m_t(F)
 \le-\inf_{x\in F}\mathcal I_{\mathcal J}(x);
\]
\item for every open \(G\subset\mathbb R\),
\[
 \liminf_{t\to\infty}\frac1t\log\mathfrak m_t(G)
 \ge-\inf_{x\in G\cap\mathcal X_{\mathcal J}}\mathcal I_{\mathcal J}(x).
\]
\item if \(\Gamma\) is differentiable on \(\mathcal J\) and
\(|\Gamma'(\theta_n)|\to\infty\) whenever \(\theta_n\) approaches a finite
endpoint of \(\mathcal J\) from within \(\mathcal J\) (a vacuous condition when
\(\mathcal J=\mathbb R\)), then
\((\mathfrak m_t)\) satisfies the LDP with good rate function
\(\mathcal I_{\mathcal J}\).
\end{enumerate}
\end{theorem}

\noindent The proof is given in Appendix~\ref{ellapp:app:GE-proof}. In the application below, we take
$\mathcal J=\operatorname{int}D$ and $\Gamma=\Lambda$.
Convexity of $\bar\Lambda$ implies that
$\mathcal I_{\operatorname{int}D}=I$, even when
$D$ contains finite endpoints.


\subsection{Proof of the main theorem}

\begin{lemma}[SCGF from every fixed initial state]
\label{ellapp:lem:fixed-start-scgf}
Under Assumptions~\ref{ellapp:a:E} and~\ref{ellapp:a:L}, suppose
\(0\in\operatorname{int}D\).  Then, for every \(z\in\mathbb R^d\) and every
\(\theta\in\operatorname{int}D\),
\[
 \lim_{t\to\infty}\frac1t\log\mathbb E_z e^{\theta W_t}
 =\Lambda(\theta).
\]
\end{lemma}
\begin{proof}
Fix \(z,\theta\), choose a ball \(B\) about \(z\), and let
\[
 F_{t,R}^{\theta}(x)
 :=\mathbb E_x[e^{\theta W_t}\mathbf1_{\{t<\tau_R\}}].
\]
For all sufficiently large \(R\), this function solves
\(\partial_tF=L_\theta F\) on a fixed compact cylinder containing
\(B\).  All coefficients and the potential are bounded on that cylinder.
The bounded-potential comparison and local parabolic Harnack argument
in the proof of Proposition~\ref{ellapp:thm:converse} therefore give, for
\(t>2\),
\[
 F_{t,R}^{\theta}(z)
 \le C_{z,\theta}\inf_{x\in B}F_{t+1,R}^{\theta}(x)
 \le\frac{C_{z,\theta}}{\mu(B)}
       \mathbb E_\mu e^{\theta W_{t+1}}.
\]
The constant does not depend on \(t\) or \(R\).  Nonexplosion and
monotone convergence, followed by Lemma~\ref{ellapp:lem:scgf-global}, yield
\begin{equation}\label{ellapp:eq:fixed-start-moment-upper}
 \limsup_{t\to\infty}\frac1t\log\mathbb E_z e^{\theta W_t}
 \le\Lambda(\theta).
\end{equation}

For the reverse inequality, take \(m>|z|\) and a positive Dirichlet
eigenfunction \(h_{m,\theta}\) on \(B_m\).  Its killed-semigroup
eigenrelation and positivity give
\[
 \mathbb E_z e^{\theta W_t}
 \ge T_{t,m}^\theta1(z)
 \ge e^{t\lambda_m(\theta)}
       \frac{h_{m,\theta}(z)}{\max_{\overline B_m}h_{m,\theta}}.
\]
First let \(t\to\infty\), with \(m\) fixed, and then let \(m\to\infty\).
Lemma~\ref{ellapp:lem:dirichlet-interior} gives the lower bound
\(\Lambda(\theta)\).  Together with
\eqref{ellapp:eq:fixed-start-moment-upper}, this proves the assertion
without using an LDP lower bound.
\end{proof}


\begin{proof}[Proof of Theorem~\ref{ellapp:rem:abstract}]
By Lemma~\ref{ellapp:lem:one-positive-tilt}, the positive-tilt hypothesis implies that $e_p<\infty$ and $0\in\operatorname{int}D$. If \(q\equiv0\), uniform ellipticity gives \(u\equiv0\), hence
\(c\equiv0\) and \(W_t\equiv0\) pathwise.  Under every initial law,
\(W_t/t\) has law \(\delta_0\) and satisfies the LDP with good rate
\[
 I_0(x)=
 \begin{cases}
  0,&x=0,\\
  +\infty,&x\ne0.
 \end{cases}
\]
In this case \(\Lambda\equiv0\), \(D=\mathbb R\), and both asserted
symmetries are immediate.  We henceforth suppose \(q\not\equiv0\).
Continuity of \(q\) and strict positivity of the invariant density give
\(e_p>0\).

Step 1: SCGF and upper bound.
Set \(\mathcal J:=\operatorname{int}D\), so \(0\in \mathcal J\).
Lemma~\ref{ellapp:lem:scgf-global} gives a finite convex real-analytic SCGF
on \(\mathcal J\), with \(\Lambda(\theta)=\Lambda(-1-\theta)\).
Lemma~\ref{ellapp:lem:fixed-start-scgf} gives the same moment limit
under every \(P_z\).

We first record the interior representation of the rate function:
\begin{equation}\label{ellapp:eq:interior-conjugate}
 I(x)=\sup_{\theta\in \mathcal J}\{\theta x-\Lambda(\theta)\}.
\end{equation}
Indeed, \(\bar\Lambda=+\infty\) off \(D\).  At an endpoint belonging
to \(D\), convexity makes its value at least the one-sided limit from
\(\mathcal J\); its contribution to the conjugate is therefore no larger than
the supremum over \(\mathcal J\).  This proves
\eqref{ellapp:eq:interior-conjugate} while retaining the original
definition of \(I\), which is available before the SCGF limit is known.

Apply Theorem~\ref{ellapp:thm:GE} to the laws of \(W_t/t\) under
\(P=P_\mu\) or \(P=P_z\), with \(z\) arbitrary and fixed.
For sufficiently small \(h>0\) with \(\pm h\in \mathcal J\), the finite moment
limits and exponential Markov inequalities give exponential tightness
as in Appendix~\ref{ellapp:app:GE-proof}.
Together with \eqref{ellapp:eq:interior-conjugate}, part~\textnormal{(a)}
therefore gives the good closed-set upper bound for both choices of
\(P\), without any steepness assumption.

The symmetry of \(\bar\Lambda\), with the substitution
\(\eta=-1-\theta\) in its conjugate, gives
\(I(x)=I(-x)-x\) for every \(x\in\mathbb R\).

Step 2: lower bound in the steep case.
If \(\theta_+=\infty\), then \(\mathcal J=\mathbb R\), and the finite-endpoint
steepness condition is vacuous.  If \(\theta_+<\infty\) and
\(\Lambda_+=\infty\), convexity forces \(x_+=\infty\).
If \(\theta_+,\Lambda_+<\infty\) but \(x_+=\infty\), the SCGF is
steep at the right endpoint.  Reflection gives the corresponding
left-endpoint statement.  In all three cases,
Theorem~\ref{ellapp:thm:GE}\textnormal{(c)} supplies the lower bound,
and hence completes the LDP under both choices of \(P\).

Step 3: lower bound at finite non-steep endpoints.
It remains to consider \(\theta_+,\Lambda_+,x_+<\infty\).

Corollary~\ref{ellapp:cor:slopes} identifies the range of interior slopes as $(x_-,x_+)$. Lemma~\ref{ellapp:lem:dirichlet-interior} has already proved the local lower bound there for both initial conditions. 

Lemma~\ref{ellapp:lem:key-endpoint} gives the local lower bounds on
\(x\ge x_+\) and \(x\le x_-\), under \(P_\mu\) and under every
\(P_z\).  Hence the local lower bound holds at every finite-rate point.
For an open set \(G\), the required bound is trivial if
\(\inf_G I=+\infty\).  Otherwise choose \(x\in G\) with
\(I(x)\le\inf_G I+\varepsilon\), apply the local bound, and let
\(\varepsilon\downarrow0\).  Together with the good closed-set upper
bound from Step~1, this proves the theorem for both stationary and fixed
initial conditions.
\end{proof}

\section{Examples and limitations}\label{ellapp:sec:examples}

We first illustrate nonreversible diffusions covered by our theorems,
including Gaussian and nonlinear models with unbounded
entropy production density. We then present an example with
finite non-steep endpoints, followed by two examples showing
the limitations of finite entropy production and of heavy-tailed
initial distributions. Proofs of the relevant claims are
collected in Appendix~\ref{ellapp:app:example-proofs}.

We call $q$ coercive if $q(x)\to\infty$ as $|x|\to\infty$.

\begin{example}[Nonreversible diffusions covered by the theorem]
	\label{ellapp:prop:covered-classes}
	The following classes satisfy the hypotheses of
	Theorem~\ref{ellapp:prop:QH-inputs}.
	
	\begin{enumerate}
		\renewcommand{\labelenumi}{\textnormal{(\alph{enumi})}}
		
		\item \textit{Nonreversible gradient diffusions.}
		
		Let $V\in C_{\rm loc}^{3,\alpha}(\mathbb R^d)$ satisfy
		$V(x)\to+\infty$ as $|x|\to\infty$, with
		$Z:=\int e^{-V}\,dx<\infty$. Let
		$u\in C_{\rm loc}^{1,\alpha}(\mathbb R^d;\mathbb R^d)$ satisfy
		$\operatorname{div}(e^{-V}u)=0$. Put
		\[
		A=\operatorname{Id}_d,\qquad
		\rho=Z^{-1}e^{-V},\qquad
		b=-\tfrac12\nabla V+u.
		\]
		Suppose that, for some $\beta\in(0,1)$,
		\[
		H_{V,u}:=\frac{1-\beta}{2}|\nabla V|^2
		-\frac12\Delta V-u\cdot\nabla V
		\longrightarrow\infty
		\]
		and that $4|u|^2\le C H_{V,u}$ outside a compact set.
		
		\item \textit{Multidimensional Ornstein--Uhlenbeck processes.}
		Consider
		\[
		dX_t=BX_t\,dt+\Sigma\,d\mathsf B_t,
		\]
		where every eigenvalue of $B$ has negative real part and
		$Q:=\Sigma\Sigma^T$ is positive definite.
		This class includes the magnetic-field and
		normal commuting Gaussian models studied in
		\cite{ChenGeXiong2015,BudhirajaChenXu2020}.
		
		\item \textit{A nonlinear example with unbounded entropy production.}
		In dimension two, let
		\[
		\mathsf R=
		\begin{pmatrix}0&-1\\1&0\end{pmatrix},
		\qquad
		V(x)=\frac14|x|^4,\qquad
		u(x)=|x|^2\mathsf Rx,
		\]
		and set
		\[
		b(x)=-\frac12|x|^2x+|x|^2\mathsf Rx.
		\]
		Then $u\cdot\nabla V=0$ and
		$\operatorname{div}(e^{-V}u)=0$. Taking $\beta=1/2$ gives
		\[
		H_{V,u}(x)=\frac14|x|^6-2|x|^2,
		\qquad q(x)=4|x|^6.
		\]
		Thus $H_{V,u}\asymp |x|^6$ and
		$q\le C H_{V,u}$ outside a compact set.
		In particular, both the stationary current velocity
		and the entropy production density are unbounded.
		
		The construction also permits multiwell potentials.
		For $\psi\in C_c^\infty(\mathbb R^2)$, set
		\[
		\widetilde V=V+\psi,\qquad
		\widetilde u=\mathsf R\nabla\widetilde V,\qquad
		\widetilde b=-\tfrac12\nabla\widetilde V+\widetilde u.
		\]
		Antisymmetry of $\mathsf R$ gives
		$\operatorname{div}\widetilde u=0$ and
		$\widetilde u\cdot\nabla\widetilde V=0$.
		Hence $\widetilde\rho\propto e^{-\widetilde V}$
		is invariant. Since the perturbation is compactly
		supported, the tail conditions remain unchanged.
	\end{enumerate}
	
	Consequently, all these models satisfy the full LDP
	and the Gallavotti--Cohen symmetry of
	Theorem~\ref{ellapp:prop:QH-inputs}.

	The proof is given in
	Appendix~\ref{ellapp:app:proof-covered-classes}.
\end{example}

\begin{example}[a nonlinear bounded-\(q\) diffusion model]
In \(\mathbb R^2\), let
\[
 A=\operatorname{Id}_2,\qquad
 \rho(x)=\pi^{-1}e^{-|x|^2},\qquad
 b(x)=-x+\frac{\mathsf Rx}{\sqrt{1+|x|^2}}.
\]

Here \(u(x)=\mathsf Rx/\sqrt{1+|x|^2}\) satisfies \(\operatorname{div}(\rho u)=0\), so \(\rho\) is invariant.
Moreover,
\[
 q(x)=4|u(x)|^2=\frac{4|x|^2}{1+|x|^2}
\]
is bounded and nonconstant.  With \(\Psi=H=|x|^2/2\),
\[
 L\Psi=1-|x|^2,\qquad \Gamma_\Psi=|x|^2,
\]
so Assumption~\ref{ellapp:a:L} holds, for instance with
\(\beta_*=1/2\).  Thus Corollary~\ref{ellapp:cor:boundedq} yields a full LDP with Gallavotti--Cohen symmetry, \(D=\mathbb R\), and a globally real-analytic SCGF for this nonlinear, nonreversible diffusion.
\end{example}

\begin{example}[an unbounded state-dependent diffusion matrix]
\label{ellapp:rem:unbounded-diffusion}
In \(\mathbb R^2\), put \(r=|x|\), fix \(\omega\ne0\), and take
\[
 A(x)=(1+r^2)\operatorname{Id}_2,\qquad
 b(x)=-(1+r^2)x+\omega(1+r^2)\mathsf Rx,
\]
with the rotation matrix \(\mathsf R\) defined above.
The It\^o drift in \eqref{ellapp:eq:sde} is
\(-r^2x+\omega(1+r^2)\mathsf Rx\), since
\(\tfrac12\operatorname{div}A=x\).
For \(\Psi=r^2/2\),
\[
 L\Psi=1+r^2-r^4,\qquad \Gamma_\Psi=r^2+r^4.
\]
Thus Assumption~\ref{ellapp:a:L} holds with \(\beta_*=1\) and
\(H=r^4/4\) when \(r^2\ge3+\sqrt{13}\); Assumption~\ref{ellapp:a:E}
holds because the coefficients are smooth and \(A\ge\operatorname{Id}_2\).
Nonexplosion also follows directly from
\(L(1+r^2)=2+2r^2-2r^4\le2(1+r^2)\).

The normalized density \(\rho(x)=\pi^{-1}e^{-r^2}\) is invariant:
the current \(b\rho-\tfrac12A\nabla\rho
=\omega(1+r^2)\rho\,\mathsf Rx\) is divergence free.
Uniqueness follows from Lemma~\ref{ellapp:a:M}.
Consequently the stationary current velocity and the corresponding function \(q\) are
\[
 u(x)=\omega(1+r^2)\mathsf Rx,\qquad
 q(x)=4\omega^2(r^2+r^4).
\]
For \(r\ge1\), \(q\le32\omega^2H\), so
Assumption~\ref{ellapp:a:QH} holds for the same Lyapunov pair.
This example has unbounded \(A\), \(u\), and \(q\), and its entropy
production rate is \(e_p=6\omega^2\).
Theorem~\ref{ellapp:prop:QH-inputs} therefore applies.
\end{example}

The next example shows that a finite non-steep endpoint can occur even for a diffusion with Gaussian invariant density and coercive entropy production density \(q\). The construction uses a radius-dependent rotational drift, which preserves the Gaussian stationary law and the radial Ornstein--Uhlenbeck dynamics while modifying the entropy production. By choosing the rotation speed appropriately, we obtain a tilted operator with a normalizable ground state at the critical parameter and a finite endpoint slope. The spectral analysis is given in Appendix~\ref{ellapp:app:proof-nonsteep-example}.

\begin{example}[A diffusion with finite non-steep endpoints]
\label{ellapp:prop:nonsteep-example}
Put \(r=|x|\), \(s=(1+r^2)^{1/2}\), \(a=1/4\), and
\[
 \mathfrak w(r)=a-\frac a2(s^{-1}+s^{-3})
       +\frac{a^2}{2}\frac{r^2}{s^2}.
\]
With the removable value
\(\omega(0)=\sqrt{7/128}\), define the diffusion directly by
\[
 A=\operatorname{Id}_2,\qquad
 \omega(r)=\frac12\sqrt{\frac12-\frac{\mathfrak w(r)}{r^2}},\qquad
 b(x)=-x+\omega(r)\mathsf Rx .
\]
Then the diffusion with generator \(L=\frac12\Delta+b\cdot\nabla\) has
invariant density
\(\rho(x)=\pi^{-1}e^{-r^2}\).  Its function \(q\) is
\[
 q(r)=4\omega(r)^2r^2=\frac{r^2}{2}-\mathfrak w(r).
\]
The coefficients are smooth and uniformly elliptic and satisfy
Assumptions~\ref{ellapp:a:E},~\ref{ellapp:a:L},
and~\ref{ellapp:a:QH}; moreover,
\(q\) is coercive.
In particular, $e_p<\infty$.  Nevertheless,
\[
 D=[-2,1],\qquad \theta_+=1,\qquad \bar\Lambda(1)=\frac34.
\]
Define $\varphi_*(r)=e^{-a(s-1)}$ and
\[
 Q_*:=\frac{\int_{\mathbb R^2}q(x)\varphi_*(x)^2\,dx}{\int_{\mathbb R^2}\varphi_*(x)^2\,dx}.
\]
Then $x_+:=\lim_{\theta\uparrow1}\Lambda'(\theta)=3Q_*/2<\infty$. Lemma~\ref{ellapp:lem:key-endpoint}, with $\theta_+=1$ and $\Lambda_+=3/4$, gives
\[
I(y)=y-\frac34\quad(y\ge x_+),\qquad
I(y)=-2y-\frac34\quad(y\le-x_+).
\]

Numerically $Q_*\simeq12.4431$ and the affine branch begins at $x_+\simeq18.6647$. 
Thus, even with Gaussian stationarity, coercive \(q\), and the stated Lyapunov conditions, the SCGF need not be steep; nevertheless, the full LDP holds, with the affine tails displayed above.

The proof is given in Appendix~\ref{ellapp:app:proof-nonsteep-example}. 
\end{example}

In contrast to the preceding example, the next diffusion has finite entropy production and coercive \(q\), but fails to satisfy \(0\in\operatorname{int}D\). In fact, its entropy production is not exponentially tight at speed \(t\), despite satisfying Assumptions~\ref{ellapp:a:E} and~\ref{ellapp:a:L}.

\begin{example}[Finite entropy production without exponential tightness]
\label{ellapp:prop:bare-failure}
In dimension two take
\begin{align*}
 A&=\operatorname{Id}_2,
 &\rho(x)&=\pi^{-1}e^{-|x|^2},\\
 g(s)&=\frac{e^{s/2}}{(1+s)^{3/2}},
 &u(x)&=g(|x|^2)\mathsf Rx,
 &b(x)&=-x+u(x).
\end{align*}
This diffusion satisfies Assumptions~\ref{ellapp:a:E} and \ref{ellapp:a:L}, and
its function \(q\) is coercive, but
\[
 q(x)=\frac{4|x|^2e^{|x|^2}}{(1+|x|^2)^3},\qquad
 e_p=1,\qquad \theta_+=0.
\]
For every \(a>0\),
\begin{equation}\label{ellapp:eq:bare-failure}
 \lim_{t\to\infty}\frac1t\log P_\mu\{W_t/t\ge a\}=0.
\end{equation}
Consequently the laws of \(W_t/t\) are not exponentially tight at speed
\(t\), and no speed-\(t\) LDP with a good rate function holds.

The proof is given in Appendix~\ref{ellapp:app:proof-bare-failure}.
\end{example}

\begin{example}[Heavy-tailed initial laws can destroy exponential tightness]
\label{ellapp:prop:initial-law-failure}
Fix \(\omega\ne0\), and consider the rotational Ornstein--Uhlenbeck
diffusion on \(\mathbb R^2\) given by
\[
 A=\operatorname{Id}_2,\qquad
 b(x)=-x+\omega\mathsf Rx,
 \qquad \rho(x)=\pi^{-1}e^{-|x|^2}.
\]
It satisfies Assumptions~\ref{ellapp:a:E},~\ref{ellapp:a:L},
and~\ref{ellapp:a:QH}.  Hence the conclusions of
Theorem~\ref{ellapp:prop:QH-inputs} hold under \(P_\mu\) and under \(P_z\) for
every fixed \(z\in\mathbb R^2\).

Fix \(\alpha>0\), and let \(\nu\) be the rotationally invariant probability
for which \(S_0:=|X_0|^2\) has tail
\[
 \nu\{S_0>s\}=(1+s)^{-\alpha},\qquad s\ge0.
\]
Write \(P_\nu:=\int_{\mathbb R^2}P_z\,\nu(dz)\).
Then, for every \(\theta>0\) and \(t>0\),
\[
 \mathbb E_\nu e^{\theta W_t}=+\infty,
\]
and, for every \(a>0\),
\begin{equation}\label{ellapp:eq:initial-law-failure}
 \lim_{t\to\infty}\frac1t\log
 P_\nu\{W_t/t\ge a\}=0.
\end{equation}
Consequently the laws of \(W_t/t\) under \(P_\nu\) are not exponentially
tight at speed \(t\), and no speed-\(t\) LDP with a good rate function
holds under this initial distribution.
\end{example}

The proof is given in Appendix~\ref{ellapp:app:proof-initial-law-failure}.

\appendix

\section{Auxiliary results for the abstract theorem}\label{ellapp:app:standard}

\subsection{Proof of Lemma~\ref{ellapp:a:M}}\label{ellapp:app:invariant-density-proof}
\begin{proof}[Proof of Lemma~\ref{ellapp:a:M}]
Since \(\Gamma_\Psi\ge0\),
\eqref{ellapp:eq:direct-multiplicative} implies the ordinary return
inequality \(L\Psi\le-H\) outside a compact set.
Local Lipschitz continuity of the coefficients gives a pathwise unique
maximal strong solution.  Since \(\Psi\) is proper and \(L\Psi\le-H\) outside a compact set, the Lyapunov criterion gives nonexplosion  \cite[Theorem~3.5]{Khasminskii2012}. The coercivity of \(H\) further yields positive recurrence and existence of an invariant probability measure, and strong Feller irreducibility then gives uniqueness  \cite[Theorem~3.7 and Ch.~4, \S\S4.4--4.7]{Khasminskii2012}.

Local regularity of invariant measures for uniformly elliptic operators
gives a density \(\rho\in W_{\rm loc}^{1,p}\) for every finite \(p>d\)
\cite[Cor.~2.9]{BogachevKrylovRockner2001}, and invariance yields the weak
stationary equation
\[
 \int_{\mathbb R^d}\rho(x)L\varphi(x)\,dx=0
 \qquad\bigl(\varphi\in C_c^\infty(\mathbb R^d)\bigr).
\]
The displayed identity says that \(L^*\rho=0\) in the sense of
distributions, where
\(L^*\) is the formal adjoint of \(L\) with respect to Lebesgue measure:
\(\langle L^*\rho,\varphi\rangle:=\int\rho L\varphi\,dx\).
In the present divergence-form convention, this is precisely
\eqref{ellapp:eq:stationary-density}.
Fix \(\alpha\) from Assumption~\ref{ellapp:a:E} and choose
\(p>\max\{2,d/(1-\alpha)\}\).  Sobolev embedding first gives
\(\rho\in C_{\rm loc}^{0,\gamma}\), \(\gamma=1-d/p>\alpha\).
We use the weak divergence-form equation
\[
 \operatorname{div}(A\nabla\rho)=2\operatorname{div}(b\rho).
\]
Since \(A\) is locally Lipschitz and
\(\operatorname{div}(b\rho)\in L^2_{\rm loc}\), the local
difference-quotient estimate gives \(\rho\in W^{2,2}_{\rm loc}\)
\cite[\S8.3]{GilbargTrudinger2001}.  The vector field \(2b\rho\) is
locally \(C^{0,\alpha}\), so the interior Schauder estimate for weak
divergence-form equations gives \(\rho\in C^{1,\alpha}_{\rm loc}\)
\cite[\S8.11]{GilbargTrudinger2001}.
For \(w_k=\partial_k\rho\in W^{1,2}_{\rm loc}\), differentiate the
weak equation to obtain
\[
 \operatorname{div}(A\nabla w_k)
 =\operatorname{div}\!\left(
  2(\partial_k b)\rho+2bw_k-(\partial_k A)\nabla\rho\right).
\]
Here the original assumptions \(A\in C^{2,\alpha}_{\rm loc}\) and
\(b\in C^{1,\alpha}_{\rm loc}\) imply that the vector field on the
right is locally \(C^{0,\alpha}\).  Applying the same weak Schauder
estimate to \(w_k\) gives \(w_k\in C^{1,\alpha}_{\rm loc}\), and hence
\(\rho\in C^{2,\alpha}_{\rm loc}\).
Let $\Omega_m\uparrow\mathbb R^d$ be bounded connected smooth domains. The local parabolic kernel theory \cite[Ch.~1, \S5; Ch.~2, \S\S1 and~4]{Friedman1964} gives strictly positive killed densities $p_m$ on these domains. The killed kernels \(p_m\) increase with \(m\), and nonexplosion identifies their monotone limit with the global transition kernel. On each compact space-time cylinder bounded away from \(t=0\), local parabolic estimates, together with the sub-Markov property of the killed semigroups, yield bounds and equicontinuity independent of sufficiently large \(m\). Consequently, the limit admits a finite continuous density \(p(t,x,y)\).

For any $t>0$ and $x,y$, a domain containing both points gives $p(t,x,y)\ge p_m(t,x,y)>0$. Finally, fix $y_0$ and a compact set $K$ with $\mu(K)>0$, and choose a domain containing $K$ and a neighborhood $V$ of $y_0$. On smaller compact neighborhoods, continuity and positivity give $p_m(t,x,y)\ge c>0$ for $x\in K$, $y\in V$. Invariance yields $\rho\ge c\mu(K)$ almost everywhere on $V$; the already established continuity of $\rho$ extends this lower bound to every point. Thus $\rho(y_0)>0$.
\end{proof}

\subsection{Proof of Lemma~\ref{ellapp:lem:integrability}}\label{ellapp:app:integrability-proof}
\begin{proof}[Proof of Lemma~\ref{ellapp:lem:integrability}]
For (a), properness and continuity imply that \(\Psi\) is bounded below.
After adding a constant, assume $\Psi\ge0$; this does not change
Assumption~\ref{ellapp:a:L}.  The assertion is immediate for
$\beta\le0$.  Fix $0<\beta\le\beta_*$ and put $V=e^{\beta\Psi}$.
The chain rule gives
\[
 \frac{LV}{V}
 =\beta\left(L\Psi+\frac{\beta_*}{2}\Gamma_\Psi\right)
  -\frac{\beta(\beta_*-\beta)}2\Gamma_\Psi
 .
\]
Here \(0<\beta\le\beta_*\) makes the second term nonpositive, so
\eqref{ellapp:eq:direct-multiplicative} gives \(LV/V\le-\beta H\)
outside a compact set.  Since \(L\Psi\), \(\Gamma_\Psi\), and \(H\) are
locally bounded, globalization gives
\[
 C_\beta^{\mathrm{drift}}:=\sup_{x\in\mathbb R^d}
 \left\{\frac{LV(x)}{V(x)}+\beta H(x)\right\}<\infty.
\]
Consequently, \(LV/V\le-\beta H+C_\beta^{\mathrm{drift}}\).
Replacing this constant by its positive part if necessary, take
\(C_\beta^{\mathrm{drift}}\ge0\).
Since $H(x)\to\infty$, there are $c,b>0$ and a compact $K$ such that
$LV\le-cV+b\mathbf1_K$. Let $\chi_m$ be increasing concave $C^2$ functions that equal the identity on
$[0,m]$ and are constant on $[2m,\infty)$. Properness of $\Psi$ makes $\chi_m(V)$ constant off a
compact set.  Thus
$\chi_m(V)-\chi_m(V)(\infty)$ is a compactly supported $C^2$ test
function.  Dynkin's formula and stationarity give, for every $t>0$,
\[
 0=\mathbb E_\mu[\chi_m(V(X_t))-\chi_m(V(X_0))]
  =\mathbb E_\mu\!\int_0^t L\chi_m(V)(X_s)\,ds
  =t\int L\chi_m(V)\,d\mu.
\]
Since
\[
 L\chi_m(V)=\chi_m'(V)LV+\frac12\chi_m''(V)\Gamma_V
 \le \chi_m'(V)LV
\]
by \(\chi_m''\le0\) and \(\Gamma_V\ge0\),
\[
 0=\int L\chi_m(V)\,d\mu
 \le\int\chi_m'(V)(-cV+b\mathbf1_K)\,d\mu.
\]
Because $\chi_m'=1$ on $\{V\le m\}$ and $0\le\chi_m'\le1$, it follows that
$c\int_{\{V\le m\}}V\,d\mu\le b$. Monotone convergence proves $\int V\,d\mu<\infty$.

For (b), enlarge the compact in Assumption~\ref{ellapp:a:L}; since
\(\Gamma_\Psi\ge0\), one has
$L\Psi\le-H+C\mathbf1_K$.  Let $\zeta_R$ be increasing concave $C^2$ truncations, equal to the identity
below $R$ and constant above $R+1$.  Since $\Psi$ is proper, $\zeta_R\circ\Psi$ is constant off a compact
set; invariance and $\zeta_R''\le0$ give
\[
 0=\int\!\left[\zeta_R'(\Psi)L\Psi
       +\frac12\zeta_R''(\Psi)\Gamma_\Psi\right]d\mu
 \le-\int\zeta_R'(\Psi)H\,d\mu+C\mu(K).
\]
Fatou's lemma yields $\int H\,d\mu<\infty$.
\end{proof}

\subsection{Proof of Lemma~\ref{ellapp:lem:ep}}\label{ellapp:app:ep-proof}
\begin{proof}[Proof of Lemma~\ref{ellapp:lem:ep}]
The deterministic-time path-law identity is
\cite[Ch.~4, \S4.1, Proposition~4.1.6]{JiangQianQian2004}; the expectation
formula and stationary law of large numbers are respectively its
Theorem~4.1.7 and Proposition~4.1.8.  Section~4.1.2 of that reference uses
stopping-time localization for the general unbounded-coefficient case.
For the precise local hypotheses used here, one may also apply
\cite[Assumptions~3.3--3.4, Theorem~4.1 and Appendix~A.3.1]{DaCostaPavliotis2023}.
In that reference's It\^o convention, the drift and diffusion matrix are
\(b+\frac12\operatorname{div}A\) and \(D=A/2\), and the irreversible
drift is \(u\).  Assumption~\ref{ellapp:a:E} gives locally Lipschitz
coefficients, while Lemma~\ref{ellapp:a:M} gives nonexplosion and a
strictly positive stationary density.  In particular
\(\operatorname{div}(D\rho)\in L^1_{\rm loc}\), the range condition
holds because \(A\) is invertible, and the required inverse-diffusion
drift is Borel.  Its stationary quadratic energy is
\(\int u^TD^{-1}u\,d\mu=e_p<\infty\).
In the present normalization, Proposition~4.1.6 reads
\[
 \frac{dP_\mu^-}{dP_\mu}
 =\exp\!\left\{-N_t-\frac12\int_0^tq(X_s)\,ds\right\}=e^{-W_t}\qquad P_\mu\text{-a.s.}
\]
Proposition~4.1.8 of \cite{JiangQianQian2004} yields the almost-sure convergence.  The \(L^1\)
convergence follows from the \(L^1\) ergodic theorem and
\(\mathbb E_\mu|N_t|/t\le(2e_p/t)^{1/2}\).  Finally, the Radon--Nikodym
identity gives
\(\operatorname{Ent}(P_\mu\mid P_\mu^-)=\mathbb E_\mu W_t=te_p\).
\end{proof}

\subsection{Proof of Theorem~\ref{ellapp:thm:GE}}\label{ellapp:app:GE-proof}
\begin{proof}[Proof of Theorem~\ref{ellapp:thm:GE}]
The pointwise limit \(\Gamma\) is convex and continuous on \(\mathcal J\).
The proofs of the upper bound and of the exposed-point lower bound in
\cite[Theorem~2.3.6(a),(b)]{DemboZeitouni1998} apply verbatim: every tilt
used there belongs to \(\mathcal J\), so only convergence on \(\mathcal J\) is needed.  For
completeness, choose \(\varepsilon>0\) with
\(\pm\varepsilon\in \mathcal J\).  The two half-line Chernoff bounds give
\[
 \limsup_{t\to\infty}\frac1t\log\mathfrak m_t\{|x|>R\}
 \le -\varepsilon R+
 \max\{\Gamma(\varepsilon),\Gamma(-\varepsilon)\}.
\]
Thus the family is exponentially tight, which upgrades the standard compact
upper bound to part~\textnormal{(a)}.  The same estimate yields
\[
 \mathcal I_{\mathcal J}(x)\ge\varepsilon|x|-
 \max\{\Gamma(\varepsilon),\Gamma(-\varepsilon)\},
\]
so \(\mathcal I_{\mathcal J}\) is good.  The exponential-change-of-measure argument in
the cited theorem gives part~\textnormal{(b)}.

For part~\textnormal{(c)}, write \(\mathcal J=(a,b)\), where either endpoint may be
infinite, and set
\[
 \alpha:=\lim_{\theta\downarrow a}\Gamma'(\theta),
 \qquad
 \beta:=\lim_{\theta\uparrow b}\Gamma'(\theta)
\]
in the extended real line.  The secant-slope inequalities show that
\(\Gamma'\) is continuous and nondecreasing.  If
\(x=\Gamma'(\theta)\) for some \(\theta\in \mathcal J\), differentiability gives
\(\partial\Gamma(\theta)=\{x\}\); equivalently, \(x\) is exposed for
\(\mathcal I_{\mathcal J}\) by \(\theta\).  Thus part~\textnormal{(b)} gives the
local lower bound on the range of \(\Gamma'\).

It remains to check the boundary of that range.  Suppose, for example,
\(\beta<\infty\).  If \(b<\infty\), the hypothesis of
part~\textnormal{(c)} excludes this case.  Hence \(b=+\infty\).  For
\(x>\beta\), monotonicity gives
\(\Gamma(\theta)\le\Gamma(\theta_0)+
\beta(\theta-\theta_0)\) for \(\theta\ge\theta_0\), and therefore
\(\mathcal I_{\mathcal J}(x)=+\infty\) by letting \(\theta\to\infty\).
If \(\mathcal I_{\mathcal J}(\beta)<\infty\), choose
\(\theta_n\uparrow b\) and put \(x_n=\Gamma'(\theta_n)\).  Unless
\(\Gamma'\) is eventually constant, in which case \(\beta\) is already an
exposed point, one may choose the sequence so that \(x_n<\beta\) and
\(x_n\uparrow\beta\).  Lower semicontinuity gives
\[
 \mathcal I_{\mathcal J}(\beta)\le\liminf_n\mathcal I_{\mathcal J}(x_n).
\]
Fix \(x_0<\beta\) in the derivative range.  Convexity on
\([x_0,\beta]\) gives
\[
 \mathcal I_{\mathcal J}(x_n)
 \le \frac{\beta-x_n}{\beta-x_0}\mathcal I_{\mathcal J}(x_0)
     +\frac{x_n-x_0}{\beta-x_0}\mathcal I_{\mathcal J}(\beta),
\]
and hence the reverse limsup inequality.  Consequently
\(\mathcal I_{\mathcal J}(x_n)\to\mathcal I_{\mathcal J}(\beta)\).  Every open neighbourhood
of \(\beta\) contains \(x_n\) for all large \(n\), so the exposed-point
lower bound passes to \(\beta\).  The argument at \(\alpha\) is the same.
The degenerate case \(\alpha=\beta\) is included: \(\Gamma\) is then
affine, and its single finite-rate slope is exposed by every parameter in
\(\mathcal J\).  We have therefore obtained the lower bound at every point where
\(\mathcal I_{\mathcal J}\) is finite.  Taking the infimum over points in the open set gives the full
lower bound.  The continuous-time parameter causes no change; see the
remark following \cite[Theorem~2.3.6]{DemboZeitouni1998}.
\end{proof}

\subsection{Proof of Proposition~\ref{ellapp:prop:H2}}\label{ellapp:app:minorization-proof}
\begin{proof}[Proof of Proposition~\ref{ellapp:prop:H2}]
Choose a bounded connected \(C^2\) domain \(D'\) with
\(C\cup B\Subset D'\), and let
\(\tau_{D'}:=\inf\{s:X_s\notin D'\}\). On $\{\tau_{D'}>\tau\}$ the coefficients $c=2A^{-1}u$ and $q=c^TAc$ are
bounded, say $q\le q_{D'}$ (Assumptions~\ref{ellapp:a:E}--\ref{ellapp:a:L}: $A^{-1}$ is locally bounded
and $\rho\in C^2$, so $u$ is locally bounded). Write
$W_\tau=N_\tau+\tfrac12\int_0^\tau q\,ds$ with $N_\tau=\int_0^\tau c^T\,dM_s$. On \(\{\tau_{D'}>\tau\}\), we have
\(\langle N\rangle_\tau=\int_0^\tau q(X_s)\,ds
\le\tau q_{D'}\), and
\[
 e^{\theta W_\tau}\ \ge\ e^{-|\theta|\tau q_{D'}/2}\,e^{\theta N_\tau}
 \ \ge\ e^{-|\theta|\tau q_{D'}/2}\,Z_\tau^{D'},\qquad
 Z_s^{D'}:=\exp\bigl(\theta N_{s\wedge\tau_{D'}}
 -\tfrac12\theta^2\langle N\rangle_{s\wedge\tau_{D'}}\bigr),
\]
on the event $\{\tau_{D'}>\tau\}$, because
$\tfrac12\theta^2\langle N\rangle_\tau\ge0$.  On the fixed horizon
$[0,\tau]$, the stopped process $(Z_s^{D'})_{0\le s\le\tau}$ is a
\emph{uniformly integrable} martingale of mean one: $\langle N\rangle_{\tau\wedge\tau_{D'}}\le\tau q_{D'}$, so
$\mathbb E_x\exp\bigl(\tfrac12\theta^2\langle N\rangle_{\tau\wedge\tau_{D'}}\bigr)\le e^{\theta^2\tau q_{D'}/2}<\infty$
and Novikov's criterion applies.  By Girsanov's theorem \cite{Girsanov1960},
$Z_\tau^{D'}$ is the density of the law $\widetilde{\mathbb P}_x$
of the diffusion with divergence-form drift $b+\theta Ac=b+2\theta u$ and the same $A$ (the change of measure is on
paths stopped at $\tau_{D'}$, where all coefficients are bounded). Hence
\[
 T_\tau^\theta\mathbf 1_E(x)\ \ge\ e^{-|\theta|\tau q_{D'}/2}\,
 \mathbb E_x\bigl[Z_\tau^{D'}\mathbf 1_E(X_\tau)\mathbf 1_{\{\tau_{D'}>\tau\}}\bigr]
 \ =\ e^{-|\theta|\tau q_{D'}/2}\,\widetilde{\mathbb P}_x\bigl(X_\tau\in E,\ \tau_{D'}>\tau\bigr).
\]
By the local coefficient properties noted above, the tilted diffusion is
uniformly elliptic on $D'$ with H\"older coefficients. Its
\emph{Dirichlet} transition density $p^{D'}(\tau,x,y)$ on \(D'\) --- the density of the process killed on
exiting $D'$ --- therefore exists classically and is jointly continuous, by the parametrix and Dirichlet-kernel constructions for
H\"older coefficients \cite[Ch.~1, \S\S2--5 and Ch.~3, \S\S3, 7]{Friedman1964}, and is strictly positive in the interior by the parabolic strong
maximum principle \cite[Chapter~2, Section~1]{Friedman1964}.
Compactness therefore gives
$c_0:=\min_{C\times B}p^{D'}(\tau,\cdot,\cdot)>0$.
Therefore $\widetilde{\mathbb P}_x(X_\tau\in E,\ \tau_{D'}>\tau)\ge c_0\,\mathrm{Leb}(E\cap B)$ uniformly for
$x\in C$. Take $\eta_B:=\mathrm{Leb}(\cdot\cap B)/\mathrm{Leb}(B)$ and
$m:=c_0\,\mathrm{Leb}(B)\,e^{-|\theta|\tau q_{D'}/2}$. For an exhaustion $(C_n)$, choose radii
$R_n\uparrow\infty$ with $C_n\subset B(0,R_n)^\circ$ and apply the preceding construction with
$B_n=\overline{B(0,R_n)}$.
\end{proof}

\subsection{Proof of Proposition~\ref{ellapp:prop:H3}}\label{ellapp:app:local-regularity-proof}
\begin{proof}[Proof of Proposition~\ref{ellapp:prop:H3}]
Put $g=f\mathbf1_K$. Since $g$ is bounded and $\inf\mathcal W>0$, one has
$g\in B_{\mathcal W}$. We justify the backward equation by localization.  Let
$D_m\uparrow\mathbb R^d$ be a smooth bounded exhaustion, let
$\sigma_m$ be the exit time from $D_m$, and set
\[
 v_m(t,x):=\mathbb E_x\!\left[e^{\theta W_t}g(X_t)
 \mathbf1_{\{t<\sigma_m\}}\right],\qquad x\in D_m.
\]
On $D_m$ the stopped bracket and all coefficients are bounded.  With
\[
 Z_s^{\sigma_m}:=\exp\!\left\{\theta N_{s\wedge\sigma_m}
       -\frac{\theta^2}{2}\langle N\rangle_{s\wedge\sigma_m}\right\},
\]
writing
$e^{\theta W_t}=Z_t^{\sigma_m}\exp\{\kappa(\theta)\int_0^tq(X_s)ds\}$
on $\{t<\sigma_m\}$, the stopped Girsanov theorem followed by the bounded-domain
Feynman--Kac theorem shows that $v_m$ is the Dirichlet solution of
\[
 \partial_tv_m=L_\theta v_m\quad\hbox{on }(0,\infty)\times D_m,
 \qquad v_m(0,\cdot)=g,\qquad v_m|_{\partial D_m}=0.
\]
This statement is first obtained for smooth $g$ and then for bounded measurable $g$ by bounded
approximation and the killed kernel.  No global stochastic exponential is used.

Let $v(t,x):=T_t^\theta g(x)$.  Positivity and
\eqref{ellapp:eq:semibound} give, uniformly in $m$,
\[
 |v_m(t,x)|\le T_t^\theta|g|(x)
 \le\|g\|_{\mathcal W}e^{\gamma(\theta)t}\mathcal W(x).
\]
Hence $(v_m)$ is uniformly bounded on every compact positive-time cylinder.  Nonexplosion gives
$\mathbf1_{\{t<\sigma_m\}}\to1$, and the integrable majorant
$e^{\theta W_t}|g(X_t)|$ gives $v_m(t,x)\to v(t,x)$ by dominated convergence.
By the same local coefficient properties, the operator
$L_\theta=L+2\theta u\cdot\nabla+\kappa(\theta)q$ is uniformly parabolic
with bounded H\"older coefficients on every compact positive-time cylinder.

Interior parabolic estimates
\cite[Ch.~4, \S4]{Friedman1964} make $(v_m)$ precompact in a local H\"older space on every
cylinder separated from time zero.  Every convergent subsequence has the pointwise limit $v$ and
passes in the weak equation to $\partial_tv=L_\theta v$; uniqueness of the pointwise limit removes the
subsequence.  Interior Schauder estimates then give
$v\in C_{\rm loc}^{1+\alpha/2,2+\alpha}((0,\infty)\times\mathbb R^d)$.
In particular $T_\tau^\theta(f\mathbf1_K)=v(\tau,\cdot)$ is continuous on $\mathbb R^d$.
\end{proof}

\section{Proofs of the examples}\label{ellapp:app:example-proofs}

This appendix proves the four examples with deferred proofs stated in
Section~\ref{ellapp:sec:examples}; their models and notation remain
as defined there.

\subsection{Proof of Example~\ref{ellapp:prop:covered-classes}}\label{ellapp:app:proof-covered-classes}
\begin{proof}[Proof of Example~\ref{ellapp:prop:covered-classes}]
In (a), the weighted divergence-free identity makes \(\rho\,dx\)
invariant and identifies \(u\) as the current velocity.  Taking
\(\Psi=V\) gives
\[
 L\Psi+\frac\beta2\Gamma_\Psi
 =\frac12\Delta V-\frac{1-\beta}{2}|\nabla V|^2
   +u\cdot\nabla V
 =-H_{V,u}.
\]
Thus \(H_{V,u}\) satisfies the Lyapunov condition in Assumption~\ref{ellapp:a:L} outside a compact set.
Since \(q=4|u|^2\), the final hypothesis is
Assumption~\ref{ellapp:a:QH}; the stated regularity gives
Assumption~\ref{ellapp:a:E}.

For (b), let \(P>0\) be the solution of the Lyapunov equation
\(B^TP+PB=-\operatorname{Id}_d\), and set \(\Psi(x)=x^TPx\).  Then
\[
 L\Psi=\operatorname{tr}(QP)-|x|^2,
 \qquad
 \Gamma_\Psi=4x^TPQP x.
\]
Choosing \(\beta_*>0\) sufficiently small yields
Assumption~\ref{ellapp:a:L} with \(H\) comparable to \(|x|^2\) outside a
compact set.  The invariant density is Gaussian, so its current
velocity is linear and \(q\) is a quadratic form.  Hence \(q\le C_qH\)
outside a compact set, proving Assumption~\ref{ellapp:a:QH}.
\end{proof}

\subsection{Proof of Example~\ref{ellapp:prop:nonsteep-example}}\label{ellapp:app:proof-nonsteep-example}
\begin{proof}
For \(t=(1+r^2)^{-1/2}\in(0,1]\), direct simplification gives
\[
 \frac{\mathfrak w(r)}{r^2}
 =\frac{t^2(4t^2+5t+9)}{32(1+t)}
 \in[0,9/32].
\]
The quotient extends smoothly as a function of \(r^2\) at the origin,
with value \(9/32\).  Consequently \(\omega^2\) is a smooth function
of \(r^2\), bounded between \(7/128\) and \(1/8\), so its positive
square root has the stated value \(\omega(0)=\sqrt{7/128}\).
The coefficients are therefore smooth with linear growth, and
\[
 \tfrac7{32}r^2\le q(r)\le\tfrac12r^2,
\]
in particular \(q\) is coercive.  The tangential field
\(u(x)=\omega(r)\mathsf Rx\) satisfies
\(\operatorname{div}(\rho u)=0\), so \(\rho\) is invariant.
With \(\Psi=H=r^2/2\),
\[
 L\Psi=1-r^2,\qquad \Gamma_\Psi=r^2=2H,\qquad q\le H.
\]
Hence \(L\Psi+\Gamma_\Psi/4\le-H\) outside a compact set,
and Assumptions~\ref{ellapp:a:E},~\ref{ellapp:a:L},
and~\ref{ellapp:a:QH} hold with \(\beta_*=1/2\).

For radial functions the rotational term vanishes.  Conjugating by
\(\rho^{1/2}\), and writing \(\kappa=\theta(1+\theta)/2\), reduces the
stationary moment to the operator below on \(L^2(dx)\).  In the remainder of
this proof, brackets without a subscript denote the \(L^2(dx)\) inner
product:
\[
\mathcal H_\kappa
=-\tfrac12\Delta+\tfrac{1-\kappa}{2}r^2+\kappa\mathfrak w(r)-1 .
\]
For \(\kappa\le1\), let \(\mathcal H_\kappa\) denote the Friedrichs
realization of the closed, lower-bounded form
\[
 \mathfrak h_\kappa[f]
 =\frac12\int|\nabla f|^2\,dx
  +\int\left[\frac{1-\kappa}{2}r^2
             +\kappa\mathfrak w(r)-1\right]|f|^2\,dx .
\]
Its form domain is
\[
 \mathcal D(\mathfrak h_\kappa)
 =\left\{f\in H^1(\mathbb R^2):
   \int\left(\frac{1-\kappa}{2}r^2
             +\kappa\mathfrak w(r)-1\right)_+|f|^2\,dx<\infty\right\}.
\]
In particular, \(\mathcal D(\mathfrak h_1)=H^1(\mathbb R^2)\), because
\(\mathfrak w-1\) is bounded.
For \(\kappa<1\), its potential tends to \(+\infty\) as \(r\to\infty\).  Moreover
\[
 \frac{\varphi_*'}{\varphi_*}=-a\frac r s,\qquad
 \frac{\varphi_*''}{\varphi_*}
 =-\frac a{s^3}+a^2\frac{r^2}{s^2},
\]
and hence, using \(\Delta\varphi_*=\varphi_*''+r^{-1}\varphi_*'\) in
dimension two,
\[
 \frac{\Delta\varphi_*}{\varphi_*}
 =-a(s^{-1}+s^{-3})+a^2\frac{r^2}{s^2}.
\]
The definition of \(\mathfrak w\) therefore gives
\[
\mathcal H_1\varphi_*=-\tfrac34\varphi_*,
\qquad
\langle\varphi_*g,(\mathcal H_1+\tfrac34)\varphi_*g\rangle
=\tfrac12\int_{\mathbb R^2}\varphi_*^2|\nabla g|^2\,dx
\]
first for compactly supported smooth \(g\), and then on the closure
of \(C_c^\infty\) in the norm
\(\bigl(\|\varphi_*g\|_2^2+
\int\varphi_*^2|\nabla g|^2dx\bigr)^{1/2}\).
The ground-state transform identifies this weighted closure with the form
domain of \(\mathcal H_1+3/4\): truncation followed by mollification
approximates every form-domain element.  Thus the displayed identity is
the closed quadratic-form identity, not merely a calculation on a core.
Write \(E(\kappa):=\inf\operatorname{Spec}(\mathcal H_\kappa)\).  The preceding
identity therefore shows that
\(E(1)=-3/4\); equality forces \(g\) to be
constant, so the eigenspace at \(E(1)\) is one-dimensional.  Since
\(\mathfrak w(r)-1\to-23/32\), multiplication by
\(\mathfrak w(r)-9/32\) is relatively compact with respect to
\(-\Delta\), meaning that the multiplication operator
\(M_{\mathfrak w-9/32}(-\Delta+1)^{-1}\) is compact, and Weyl's theorem
\cite[Theorem~XIII.14]{ReedSimonIV1978} shows that, after isolated
eigenvalues of finite multiplicity are removed, the remaining spectrum is
\([-23/32,\infty)\).  Thus the already identified one-dimensional
eigenvalue \(E(1)=-3/4\) is isolated;
Weyl's theorem is used only for this isolation.

We next relate the self-adjoint operator to the tilted
semigroup of the original diffusion. Since \(1\), \(q\),
and \(\rho\) are radial, the rotational drift in
\(L_\theta\) vanishes on radial functions. Thus, on
centered balls with Dirichlet killing, the tilted
Feynman--Kac problem agrees with that of
\(L_{\rm rev}+\kappa(\theta)q\), where
\(L_{\rm rev}=\frac12\Delta-x\cdot\nabla\).
The unitary ground-state map \(Uf=\rho^{1/2}f\)
identifies this radial Dirichlet problem with
\(-\mathcal H_{\kappa(\theta)}\).
For \(\kappa(\theta)\le1\), monotone convergence of
the nonnegative killed expectations and exhaustion
of the lower-bounded Friedrichs forms therefore give
\begin{equation}\label{ellapp:eq:example-matrix}
	\mathbb E_\mu e^{\theta W_t}
	=\int T_t^\theta1\,d\mu
	=\big\langle\rho^{1/2},
	e^{-t\mathcal H_{\kappa(\theta)}}
	\rho^{1/2}\big\rangle_{L^2(dx)}.
\end{equation}

The same killed equations identify their radial solutions with those of
the reversible Ornstein--Uhlenbeck diffusion having generator
\(L_{\rm rev}=\frac12\Delta-x\cdot\nabla\), tilted by the potential
\(\kappa q\).  Monotone exhaustion therefore also gives, for every real
\(\theta\), the extended nonnegative identity
\[
 \mathbb E_\mu e^{\theta W_t}
 =\mathbb E_\mu^{L_{\rm rev}}
       \exp\!\left\{\kappa(\theta)\int_0^tq(X_s)\,ds\right\}.
\]
This path-expectation identity does not assert a bounded global
Schr\"odinger semigroup when \(\kappa>1\).
For \(\kappa<1\), the confining Schr\"odinger operator has a simple positive
ground state at \(E(\kappa)\).  At \(\kappa=1\), the preceding calculation
shows that the isolated ground state is \(\varphi_*>0\) at
\(E(1)=-3/4\).  In either case its overlap with the strictly positive
vector \(\rho^{1/2}\) is nonzero, so the ground-state term in
\eqref{ellapp:eq:example-matrix} determines the exponential growth.
At \(\kappa=1\), more explicitly, the spectral measure of
\(\rho^{1/2}\) has an atom of mass
\(|\langle\rho^{1/2},\varphi_*\rangle|^2/\|\varphi_*\|_2^2>0\)
at \(E(1)\), while its
remaining support lies in \([E(1)+\Delta,\infty)\) for some
\(\Delta>0\).  The spectral theorem therefore gives exponential rate
\(-E(1)\) for the scalar matrix element.
Therefore the full moment limit exists whenever \(\kappa(\theta)\le1\),
including the endpoints where \(\kappa=1\), and
\[
 \lim_{t\to\infty}\frac1t\log\mathbb E_\mu e^{\theta W_t}
 =\bar\Lambda(\theta)=-E(\kappa(\theta)).
\]
On \(\operatorname{int}D\), this is the function \(\Lambda\).

For $\kappa>1$ restrict the reversible path expectation above to paths staying in $B(0,R+2)$. The corresponding Dirichlet Schr\"odinger operator on this ball has lowest eigenvalue $E_R$ and positive ground state. Its overlap with $\rho^{1/2}$ is positive, so the restricted stationary moment has exponential growth rate $-E_R$. To bound $E_R$, translate a unit $L^2$-normalized smooth test function supported in $B(0,1)$ to $Re_1$. Its kinetic energy is independent of $R$, and on its support the potential is $(1-\kappa)R^2/2+O_\kappa(R)$ since $\mathfrak w$ is bounded. The Rayleigh principle thus gives $E_R\to-\infty$. Taking $t\to\infty$ at fixed $R$ before $R\to\infty$ proves that the full extended moment limit is $+\infty$, without using a whole-space semigroup for a potential unbounded below. Consequently $D=[-2,1]$ and $\bar\Lambda(1)=3/4$.

Finally normalize \(\varphi_*\), let \(P_*\) be the orthogonal
projection onto its span, set
\(Q_*=\langle\varphi_*,q\varphi_*\rangle<\infty\), and write
\(E_\varepsilon=E(1-\varepsilon)\).  The identity
\(\mathcal H_{1-\varepsilon}=\mathcal H_1+\varepsilon q\) is understood in
quadratic-form sense, namely
\[
 \mathfrak h_{1-\varepsilon}[f]
 =\mathfrak h_1[f]+\varepsilon\int q|f|^2dx
\]
for every \(f\in\mathcal D(\mathfrak h_1)\) satisfying
\(\int q|f|^2dx<\infty\), where \(\mathfrak h_\kappa\) is the quadratic
form associated with \(\mathcal H_\kappa\).
The trial state \(\varphi_*\) gives
\[
 E_\varepsilon\le E(1)+\varepsilon Q_*.
\]
If \(\varphi_\varepsilon\) is the normalized positive eigenfunction satisfying
\(\mathcal H_{1-\varepsilon}\varphi_\varepsilon
=E(1-\varepsilon)\varphi_\varepsilon\), let
\(\Delta>0\) denote the distance from \(E(1)\) to the rest of the spectrum.
This spectral gap, together with \(q\ge0\), gives
\[
 \Delta\|(\operatorname{Id}-P_*)\varphi_\varepsilon\|_2^2
 \le \langle\varphi_\varepsilon,\mathcal H_1
       \varphi_\varepsilon\rangle-E(1)
 \le\varepsilon Q_*.
\]

Hence $\varphi_\varepsilon\to\varphi_*$ in $L^2$. From a sequence realizing the lower limit of $\langle\varphi_\varepsilon,q\varphi_\varepsilon\rangle$, extract a subsequence converging almost everywhere. Fatou's lemma for $q|\varphi_\varepsilon|^2\ge0$ then gives $\liminf_{\varepsilon\downarrow0}\langle\varphi_\varepsilon,q\varphi_\varepsilon\rangle\ge Q_*$.

On the other hand,
\[
\lim_{\varepsilon\downarrow0}
\frac{E(1-\varepsilon)-E(1)}{\varepsilon}
=Q_*
\]
because the quotient equals
\[
 \frac{\langle\varphi_\varepsilon,\mathcal H_1
 \varphi_\varepsilon\rangle-E(1)}{\varepsilon}
 +\langle\varphi_\varepsilon,q\varphi_\varepsilon\rangle,
\]
whose first term is nonnegative, while the trial-state upper bound makes the
whole quotient at most \(Q_*\).  This quadratic form argument avoids analytic perturbation theory.  With the usual left-derivative convention,
\[
 E'(1-)=\lim_{\varepsilon\downarrow0}
 \frac{E(1)-E(1-\varepsilon)}{\varepsilon}=-Q_*.
\]
Since \(\Lambda(\theta)=-E(\kappa(\theta))\) and
\(\kappa'(1)=3/2\),
\[
 \Lambda'(1-)=-E'(1-)\kappa'(1)=\frac32Q_*,
\]
which is the asserted derivative formula.
\end{proof}

\subsection{Proof of Example~\ref{ellapp:prop:bare-failure}}\label{ellapp:app:proof-bare-failure}
\begin{proof}
The Gaussian density \(\rho(x)=\pi^{-1}e^{-|x|^2}\) is invariant
because the smooth tangential field \(u\) satisfies
\(\operatorname{div}(\rho u)=0\).  With \(\Psi=H=|x|^2/2\),
\[
 L\Psi=1-|x|^2,\qquad \Gamma_\Psi=|x|^2=2H,
 \qquad L\Psi+\Gamma_\Psi/4\le-H
\]
outside a compact set.  Thus Assumptions~\ref{ellapp:a:E}--\ref{ellapp:a:L}
hold with \(\beta_*=1/2\).  Writing \(s=|x|^2\), direct calculation gives
\[
 q(s)=\frac{4se^s}{(1+s)^3},\qquad
 q'(s)=\frac{4e^s(s^2-s+1)}{(1+s)^4}>0,\qquad
 e_p=2\int_0^\infty\frac{s}{(1+s)^3}\,ds=1.
\]
Here \(S=|X|^2\) has density \(e^{-s}\mathbf1_{s>0}\) under \(\mu\).
In particular, \(q\) is increasing and coercive.

Use the usual filtration containing $X_0$, with the driving Brownian motion $\mathsf B$ independent of $X_0$. For $x\ne0$, let $O(x)$ have rows $x^T/|x|$ and $(\mathsf Rx)^T/|x|$, and set $O(0)=I_2$. The predictable orthogonal rotation $\int_0^t O(X_s)\,d\mathsf B_s$ has bracket matrix $tI_2$. By L\'evy's characterization its components $\mathsf B^r,\mathsf B^\vartheta$ form a two-dimensional Brownian motion, jointly independent of the initial sigma-field. It\^o's formula gives the following radial and entropy-production identities; the integrands vanish at $X_s=0$, so the choice of frame there does not affect them.
\begin{align*}
 dS_t&=2(1-S_t)\,dt+2\sqrt{S_t}\,d\mathsf B_t^{\,r},
 &W_t&=N_t^\vartheta+\tfrac12\mathcal Q_t,\\
 N_t^\vartheta&=2\int_0^t g(S_s)\sqrt{S_s}\,d\mathsf B_s^{\,\vartheta},
 &\mathcal Q_t&=\int_0^tq(S_s)\,ds.
\end{align*}
Pathwise uniqueness and strong existence for the radial CIR equation make $S$ a measurable function of $(S_0,\mathsf B^r)$. Thus $\mathsf B^\vartheta$ is independent of the entire radial path. Conditional on that path, $N_t^\vartheta$ is a Wiener integral with a deterministic, square-integrable integrand, hence is centred Gaussian with variance $\mathcal Q_t$.

Fix \(a>0\) and \(C>4\).  For large \(t\), set
\[
 s_t=\log t+3\log\log t+K,\qquad \delta_t=s_t^{-1},
\]
and let \(E_t=\{\inf_{0\le s\le\delta_t}S_s\ge s_t-C\}\).
Let \(\tau_t\) be the first exit time of \(S\) from
\([s_t-C,s_t+C+1]\), and let \(M\) be the martingale part of
\(S_{\cdot\wedge\tau_t}\).  Uniformly for
\(S_0\in[s_t,s_t+1]\), its bracket and the absolute drift displacement
before \(\delta_t\wedge\tau_t\) are bounded respectively by \(5\) and \(3\).
Choose \(r\in(0,C-3)\).  By the Dambis--Dubins--Schwarz representation,
on an extension if necessary, \(M_s=B_{\langle M\rangle_s}\) for a standard
Brownian motion \(B\).  On the event
\[
 \mathcal B_r:=\left\{\sup_{0\le u\le5}|B_u|\le r\right\},
\]
one has \(|S_s-S_0|\le r+3<C\) before
\(\delta_t\wedge\tau_t\).  A first exit before \(\delta_t\) would therefore
contradict this strict bound, so \(\mathcal B_r\subset E_t\).  Since
\(c_C:=P(\mathcal B_r)>0\),
\[
 \inf_{z\in[s_t,s_t+1]}
 P_z^S(E_t)\ge c_C .
\]
Here \(P_z^S\) denotes the law of the one-dimensional radial process
\(S\) started from \(S_0=z\).

On \(E_t\), monotonicity of \(q\) gives
\[
 \mathcal Q_t\ge\delta_tq(s_t-C),\qquad
 \frac{\delta_tq(s_t-C)}t\longrightarrow4e^{K-C}.
\]
Choose \(K\) with \(4e^{K-C}>4a\).  For large \(t\), \(E_t\) then implies
\(\mathcal Q_t\ge4at\), and conditional Gaussianity gives
\(P\{W_t\ge at\mid(S_s)_{s\le t}\}\ge1/2\).  Consequently
\[
 P_\mu\{W_t\ge at\}
 \ge\frac{c_C}{2}\int_{s_t}^{s_t+1}e^{-s}\,ds
 =\frac{c_{a,C}}{t(\log t)^3}.
\]
This proves \eqref{ellapp:eq:bare-failure}.  Since \(a>0\) is arbitrary,
it also gives \(\bar\Lambda(\theta)=+\infty\) for every \(\theta>0\), hence
\(\theta_+=0\), and rules out speed-\(t\) exponential tightness.
If there existed another Lyapunov pair \((\Psi,H)\)
satisfying both Assumptions~\ref{ellapp:a:L}
and~\ref{ellapp:a:QH}, then
Theorem~\ref{ellapp:prop:QH-inputs} would imply
\(0\in\operatorname{int}D\), contradicting
\(\bar\Lambda(\theta)=+\infty\) for every \(\theta>0\).
\end{proof}

\subsection{Proof of Example~\ref{ellapp:prop:initial-law-failure}}\label{ellapp:app:proof-initial-law-failure}
\begin{proof}
With \(u(x)=\omega\mathsf Rx\) and \(\Psi=H=|x|^2/2\), direct
calculation gives
\[
 q=4\omega^2|x|^2=8\omega^2H,\qquad e_p=2\omega^2,\qquad
 L\Psi=1-|x|^2,\qquad \Gamma_\Psi=|x|^2=2H.
\]
Thus \(L\Psi+\Gamma_\Psi/4\le-H\) outside a compact set, so
Assumptions~\ref{ellapp:a:L} and~\ref{ellapp:a:QH} hold with
\(\beta_*=1/2\).  Smoothness and uniform ellipticity give
Assumption~\ref{ellapp:a:E}.

Apply the Brownian rotation and radial strong-uniqueness argument of Appendix~\ref{ellapp:app:proof-bare-failure}, now with $g\equiv\omega$ and the specified initial law. This again makes the angular Brownian motion independent of the entire radial path, without imposing an initial moment condition. Writing $S_t=|X_t|^2$, one has:
\begin{align*}
 dS_t&=2(1-S_t)\,dt+2\sqrt{S_t}\,d\mathsf B_t^{\,r},\\
 W_t&=N_t^\vartheta+\tfrac12\mathcal Q_t,
 &N_t^\vartheta&=2\omega\int_0^t\sqrt{S_s}\,d\mathsf B_s^{\,\vartheta},
 &\mathcal Q_t&=4\omega^2\int_0^tS_s\,ds.
\end{align*}
Conditional on the radial path, $N_t^\vartheta$ is centred Gaussian with variance $\mathcal Q_t$, so
\begin{equation}\label{ellapp:eq:initial-law-conditional-mgf}
 \mathbb E\!\left[e^{\theta W_t}\mid(S_s)_{0\le s\le t}\right]
 =\exp\!\left\{\frac{\theta(1+\theta)}2\mathcal Q_t\right\}.
\end{equation}

For every fixed \(\delta\in(0,1/4]\), a Brownian-tube estimate gives
constants \(c_\delta,p_\delta>0\) such that, uniformly for all sufficiently
large \(s\),
\begin{equation}\label{ellapp:eq:initial-law-radial-tube}
 P_s^S\!\left\{\inf_{0\le r\le\delta}S_r\ge c_\delta s\right\}
 \ge p_\delta .
\end{equation}
Indeed, the explicit solution is
\[
 X_r=e^{(-I+\omega\mathsf R)r}X_0+Y_r,\qquad
 Y_r:=\int_0^r e^{(-I+\omega\mathsf R)(r-\ell)}\,d\mathsf B_\ell .
\]
The event
\[
 \mathcal T_\delta:=\left\{\sup_{0\le r\le\delta}|Y_r|\le1\right\}
\]
has probability \(p_\delta>0\), independent of \(X_0\).  On
\(\mathcal T_\delta\),
\[
 |X_r|\ge e^{-r}|X_0|-1\ge e^{-\delta}\sqrt s-1
 \qquad(0\le r\le\delta),
\]
which is at least \(\sqrt{c_\delta s}\) for all sufficiently large \(s\).
This proves \eqref{ellapp:eq:initial-law-radial-tube} with constants
independent of the initial angle.
On the event in \eqref{ellapp:eq:initial-law-radial-tube},
\(\mathcal Q_t\ge4\omega^2\delta c_\delta s\).  Combining this bound with
\eqref{ellapp:eq:initial-law-conditional-mgf} and integrating over the
polynomial tail of \(S_0\) shows that
\(\mathbb E_\nu e^{\theta W_t}=+\infty\) for every \(\theta>0\) and
\(t>0\), by taking \(\delta\le\min\{t,1/4\}\).

Finally fix \(a>0\) and consider \(t\ge1/4\).
Set \(\delta=1/4\), and choose \(K>0\) so large that
\(4\omega^2\delta c_\delta K\ge4a\).  On the radial-tube event and
\(S_0\in[Kt,2Kt]\), one has \(\mathcal Q_t\ge4at\).  Conditional
Gaussianity then gives
\[
 P\{W_t\ge at\mid(S_s)_{0\le s\le t}\}\ge\frac12.
\]
Moreover,
\[
 \nu\{Kt\le S_0\le2Kt\}
 =(1+Kt)^{-\alpha}-(1+2Kt)^{-\alpha}
 \ge c_{K,\alpha}t^{-\alpha}
\]
for all sufficiently large \(t\).  Hence
\(P_\nu\{W_t\ge at\}\ge
\frac12p_\delta c_{K,\alpha}t^{-\alpha}\), which proves
\eqref{ellapp:eq:initial-law-failure}.  Since \(a\) is arbitrary, speed-
\(t\) exponential tightness fails, and an LDP with a good rate function is
impossible.
\end{proof}

\begingroup
\specialsection*{Declaration of generative AI use}

The author conceived the research project, formulated its central mathematical questions, and directed its development. Generative AI tools, including OpenAI GPT models accessed through OpenClaw with skills from Rethlas, were used extensively and iteratively throughout the research and manuscript preparation.

These tools contributed substantially to developing and checking mathematical arguments, constructing examples in response to the author's questions and requirements, assisting with literature searches, and drafting and revising the manuscript. The author critically evaluated and refined proof strategies, supplied and assessed relevant literature, identified mathematical errors and gaps, and guided their correction. Through repeated rounds of substantial revision, the author shaped the overall structure and logical flow of the paper, developed and sharpened its positioning and contributions relative to the existing literature, and critically examined the mathematical arguments. The author also extensively revised the writing to improve the clarity, coherence, and precision of the mathematical exposition.

The author takes full responsibility for the mathematical content, references, and final manuscript.
\par
\endgroup

\bibliographystyle{spr-ims-number-eids}
\bibliography{references}

\end{document}